\documentclass[a4paper,11pt]{amsart}

\usepackage[T1]{fontenc}
\usepackage{lmodern}
\usepackage{tikz}

\usepackage{xcolor}

\usepackage{comment}

\usepackage{amssymb,amsmath,latexsym,amsthm}

 \usepackage{epsfig}
  \usepackage{float}

\usepackage{graphicx}
\graphicspath{ {./illustrations/} }

\usepackage[utf8]{inputenc}
 \usepackage{url} 
 \usepackage{hyperref} 

 \usepackage{color}
 \usepackage{xcolor}
 \definecolor{tocblue}{HTML}{24476B}
 \definecolor{PaperLinkBlue}{cmyk}{0.98,0.13,0,0.43}

\usepackage{hyperref}
\hypersetup{
  colorlinks=true,
  linkcolor=PaperLinkBlue,
  citecolor=PaperLinkBlue,
  urlcolor= PaperLinkBlue
}

 \usepackage{url} 
 \usepackage{hyperref}

\def\C{\mathbb{C}}
\def\R{\mathbb{R}}

\def\R{\mathbb{R}}
\def\H{\mathbb{H}}
\def\Z{\mathbb{Z}}
\def\S{\mathbb{S}}

\def\F{\mathcal {F}}

\def\U{\operatorname{U}}

\def\R{\mathbb{R}}

\def\T{\mathbb{T}}

\def\V{\mathcal{V}}
 
\def\CC{\mathcal{C}}

\def\Isom{\operatorname{Isom}}

\def\Aff{\operatorname{Aff}}
\def\Sim{\operatorname{Sim}}
\def\Id{\operatorname{Id}}
\def\PO{\operatorname{PO}}
\def\P{\operatorname{P}}

\def\PSO{\operatorname{PSO}}

\def\G{\mathcal G}

\def\D{\mathcal D}

\def\Aut{{\operatorname{Aut}}}

\def\PAdS{{\operatorname{PAdS}}}

\def\PSL{{\operatorname{PSL}}}
\def\GL{{\operatorname{GL}}}
\def\O{{\operatorname{O}}}
\def\SO{{\operatorname{SO}}}
 
\def\SL{{\operatorname{SL}}}

\def\Ein{{\operatorname{Ein}} }

\def\AdS{{\operatorname{AdS}} }
\def\PAdS{{\operatorname{PAdS}} }
\def\tr{{\operatorname{tr}}}

\def\det{{\operatorname{det}}}

\def\A{{\widetilde{A}}}
\def\HH{{\mathcal{H}}}
\def\L{{\mathcal{L}}}
\def\TH{{\widetilde{H}}}

 \newcommand{\ip}[2]{\langle #1,#2\rangle}

\newtheorem{theorem}{{Theorem}}[section]
\newtheorem{proposition}[theorem]{{Proposition}}
\newtheorem{isom.ext}[theorem]{{Trivial isometric extension}}
\newtheorem{definition}[theorem]{{Definition}}
\newtheorem{lemma}[theorem]{{Lemma}}
\newtheorem{corollary}[theorem]{{Corollary}}
\newtheorem{fact}[theorem]{{\sc Fact}}
\newtheorem{remark}[theorem]{{Remark}}
\newtheorem{example}[theorem]{{Example}}

\newtheorem*{theoremA}{Theorem A}
\newtheorem*{theoremB}{Theorem B}
\newtheorem*{theoremC}{Theorem C}

\title{Geodesic foliations of closed $\AdS$-manifolds}

\date{\today}

\author{S. Allout}
\address{Souheib Allout \newline
Faculty of Mathematics, USTHB University,
Algiers, Algeria}
\email{souheib.allout.math@gmail.com}

\author{A. Boukholkhal}
\address{Alaa Mohamed Boukholkhal \newline
UMPA, ENS de Lyon, France}
\email{mohamed.boukholkhal@ens-lyon.fr}

\author{L. Messaci} 

\address{Lamine Messaci \newline
Laboratoire de recherche AGM, CY Cergy-Paris Université, France }
\email{mmessaci@cyu.fr}

\author{A. Zeghib}
\address{Abdelghani Zeghib \newline
UMPA, ENS de Lyon, France }
\email{abdelghani.zeghib@ens-lyon.fr}

\begin{document}
\begin{center}
    \begin{abstract}
We give a complete classification of geodesic foliations of closed anti-de Sitter manifolds of dimension $1+2$. For one-dimensional foliations, we show that any spacelike or null foliation is rigid i.e., it is determined by a one-parameter subgroup in $\widetilde{\PSL}(2,\R)$. Unlike the flexible case of timelike foliations where the space of such foliations is infinite dimensional and contractible. In particular, we prove that a closed $\AdS^{1,2}$ manifold cannot admit a one-dimensional geodesic foliation of mixed causal type. The second part of the paper is devoted to the study of codimension-one geodesic laminations of closed anti-de Sitter manifolds of any dimension. We show that any geodesic lamination is in fact a rigid lightlike foliation and such a foliation exists only in dimension $1+2$. Of independent interest is our study of the geometry of a totally geodesic lightlike hypersurface in anti-de Sitter space $\PAdS^{1,n}$.
We classify its compact quotients and show that they exist precisely for $n\leq 4$.

\end{abstract}
\end{center}

\maketitle
\tableofcontents

\section{Introduction}

The anti-de Sitter space $\AdS^{1,n}$ is the $-1$-level of the quadratic form $q$ of signature $(2,n)$ on $\R^{2,n}$. This is the Lorentzian analogue of the hyperbolic space; it is a complete Lorentzian manifold of constant curvature $-1$. It is, however, not simply connected. We denote its universal cover by $\widetilde{\AdS}^{1,n}$ and its projection in $\mathbb{RP}^{n+1}$ by $\PAdS^{1,n}$, called the projective anti-de Sitter space.

Unlike the Riemannian setting, closed anti-de Sitter manifolds exist only in odd dimensions \cite{Kulkarni1981}. The first examples are obtained as follows: The Hermitian group $\U(1,d)$ preserves the Hermite-Lorentz form $h$ on $\C^{1+d}$ defined by $ h(z_0,z_1, \ldots, z_d)= -\lvert z_0 \rvert^2+\lvert z_1 \rvert^2+\ldots +\lvert z_d \rvert^2.$ The real quadratic form $h$ has signature $(2,2d)$. It follows that $\U(1,d)$ acts on the anti-de Sitter space. Moreover, this action is proper and transitive. We deduce that any cocompact lattice of $\U(1,d)$ yields a compact quotient of $\AdS^{1,2d}$.


These examples are called standard and, up to this moment, they are the only known examples in dimension $>3$. In fact, in \cite{zeghibAdS}, it is conjectured that they are the only ones. The situation in dimension $3$ is very different. Many exotic examples were given \cite{Ghys1987, Goldman1985, salein2000varietes}. In fact, a complete classification in dimension $3$ is known \cite{salein2000varietes, kassel2009quotients}. 

One of the main differences between the $3$-dimensional anti-de Sitter space and higher-dimensional ones is the simplicity of the isometry group. Indeed, the isometry group of $\AdS^{1,n}$ is the group $\O(2,n)$, and this group is not simple when $n=2$. Indeed, one can identify $\PAdS^{1,2}$ with the Lie group $\PSL(2,\R)$ endowed with its bi-invariant Killing metric. The identity component of its isometry group is therefore $\PSL(2,\R)\times \PSL(2,\R)$. On the other hand, this identification provides $\PAdS^{1,2}$ (and its universal cover $\widetilde{\AdS}^{1,2}$) with distinguished one-dimensional geodesic foliations. More precisely, geodesics in $\PSL(2,\R)$ are given by right and left cosets of one-parameter groups. One obtains then one-dimensional geodesic foliations by taking the right (or left) cosets of a fixed one-parameter group. 
\begin{definition}
    Let $M$ be a complete $\AdS^{1,2}$-manifold, i.e., a quotient of $\widetilde{\AdS}^{1,2}$. A one-dimensional foliation $\mathcal{V}$ of $M$ is called \textbf{rigid} if its lift $\widetilde{\mathcal{V}}$ to $\widetilde{\AdS}^{1,2}$ is invariant under right or left translations.
\end{definition}

 In this paper, we consider foliations of dimension one and of codimension-one. To avoid ambiguity, we denote one-dimensional foliations by $\mathcal V$, codimension-one foliations by $\mathcal F$, and laminations by $\mathcal L$; all laminations considered here will be of codimension-one.\footnote{We also considered reviving the old but beautiful term ``congruence'' for a one-dimensional foliation, but abandoned the idea upon realizing how ``reactionary'' it would be to replace the wonderful word ``foliation''!} In most cases, our foliations are geodesic.

\subsection{One-dimensional geodesic foliations}

In \cite{Riemanniangeodesicmotionsnull}, we studied one-dimensional geodesic foliations of $\AdS^{1,2}$ and its covers. Many examples were given, with leaves of different causal behavior. The situation in the compact setting is much more constrained.
\begin{theoremA}
Let $M=\widetilde{\Gamma}\backslash\widetilde{\AdS^{1,2}}$ be a closed $\AdS$-manifold and $\mathcal{V}$ be a one-dimensional geodesic foliation of $M$. Then $\mathcal{V}$ is not mixed. Moreover, we have:
\begin{itemize}
    \item If $\mathcal{V}$ is spacelike, then $\mathcal{V}$ is rigid.
     \item If $\mathcal{V}$ is null, then $\mathcal{V}$ is rigid.
      \item If $\mathcal{V}$ is timelike, then $\mathcal{V}$ is determined by a $(\Gamma_0,\rho)$-equivariant map
    $f\colon\mathbb{H}^2\to\mathbb{H}^2$ satisfying
    $$d(f(x),f(y))<d(x,y)\qquad\text{for all }x\ne y.$$
    Here, $\Gamma_0\leq \PSL(2,\R)$ is a uniform Fuchsian group, $\rho:\Gamma_0\to\PSL(2,\R)$ is a representation such that the projection of  $\widetilde{\Gamma}$ in $\PSL(2,\R)\times \PSL(2,\R)$ is the graph of $\rho$.
\end{itemize}
    
\end{theoremA}

\subsubsection{Spacelike foliations}
The behavior of spacelike geodesic foliations is similar to that of geodesic foliations in the hyperbolic Riemannian setting \cite{ZeghibGeoFoliaofHypMan, FeuillestagesGeodesiquesAppliqués, Zeghib_Foliations_locally_symmetric}. In fact, the rigidity of such foliations does not come from global properties of $M$; it is the consequence of the preservation of a finite volume along with the negative curvature aspect. In particular, the flow of such a foliation is an Anosov flow \cite{Ghys1987}. For instance, in the standard case, $\Gamma\backslash\PSL(2,\R)$ identifies with the unit tangent bundle of the hyperbolic surface $\Gamma\backslash\H^2$ and right multiplication by $\operatorname{diag}(e^t,e^{-t})$ is exactly the geodesic flow.

\subsubsection{Timelike foliations}

For the timelike case, the behavior is very similar to that of geodesic foliations of $\S^3$ (see \cite{gluck1983great}). In fact, the existence of timelike geodesic foliations in this case comes automatically from the $\AdS^{1,2}$ structure, as already proven in \cite{DancigerGueritaudKassel} (see also Remark $7.3$ in \cite{Barbotsurvey}). In fact, the analogy with foliations of $\S^3$ by great circles goes beyond this. In \cite{gluck1983great}, it is proven that the space of great-circle fibrations of $\S^3$ deformation retracts onto to two copies of $\S^2$ (Hopf fibrations). In the compact $\AdS^{1,2}$-case, we have the following.

\begin{corollary}
   Let $M$ be a closed $\AdS^{1,2}$-manifold. The space of timelike geodesic foliations of $M$ is contractible.
\end{corollary}

The characterization of timelike geodesic foliations is exactly the characterization of the existence of compact quotients in the $1+2$-dimensional case \cite{salein2000varietes,kassel2009quotients}. Hence any closed $\AdS^{1,2}$-manifold admits a timelike geodesic foliation \cite{DancigerGueritaudKassel}. This remark, if true in higher dimensions, as Barbot \cite{Barbotsurvey} states, is a first step towards proving the standardness conjecture \cite{zeghibAdS}, i.e., any closed $\AdS^{1,n}$ with $n\geq4$ is standard.

\subsubsection{Null foliations}

The null case is especially interesting in dimension $1+2$, as there is a natural correspondence \cite{Riemanniangeodesicmotionsnull} between one-dimensional null foliations and codimension-one lightlike totally geodesic foliations, obtained by taking the orthogonal distribution. In particular, one has rigid foliations in the projective case \cite{saleinthese,zeghibAdS}, and flexibility in the other covers. It is therefore important to study each compact $\AdS^{1,2}$-space on its own; passing to finite covers or finite quotients could a priori lead to different behaviors.

\subsection{Codimension-one geodesic laminations}

The rigidity of null geodesic foliations in dimension $1+2$ comes in fact from the rigidity of codimension-one lightlike foliation, since in this dimension the two are in one-to-one correspondence \cite{Riemanniangeodesicmotionsnull}. One can carry out the study of codimension-one foliations in higher dimensions, as was already announced in \cite{zeghibAdS} for the lightlike case. In fact, we can consider the general problem of codimension-one geodesic laminations:

\begin{theoremB}
        Let $M$ be a closed $\AdS^{1,n}$-manifold and $\mathcal{L}$ be a codimension-one geodesic lamination. Then $\dim M=3$ and $\mathcal{L}$ is a rigid lightlike geodesic foliation. 
\end{theoremB}

The theorem above thus gives another difference between the $1+2$-dimensional case and higher dimensions. As expected, the most challenging case is the lightlike one. It gives, in particular, an indication on the rigidity of one-dimensional null geodesic foliations in higher dimensions (since any lightlike hypersurface admits a natural one-dimensional null foliation). It is worth noting that we still don't have any example of a one-dimensional null geodesic foliation on higher-dimensional closed $\AdS$-manifolds.  

Timelike codimension-one laminations are rigid even in the universal cover $\widetilde{\AdS}^{1,n}$ in the sense that such a lamination consists of a single leaf. Spacelike laminations on the other hand,  exhibit a flexibility similar to that of laminations of the hyperbolic space. For instance, geodesic foliations $\F$ of the hyperbolic space correspond to causal curves in the de Sitter space, while spacelike foliations of $\widetilde{\AdS}^{1,n}$ correspond to maximal causal curves of the ambient space itself. The comparison is particularly interesting in the compact setting, where higher dimensional closed hyperbolic manifolds admits only finite geodesic laminations \cite{zeghib1991laminations, shah1991, ghys1992}.

 Finally, it is worth emphasizing that the obstruction provided by Theorem B is geometric rather than topological. Indeed, in \cite{mounoud2005}, it was proven that any orientable circle bundle (in particular compact quotients of $\AdS^{1,n}$) admits a Lorentz metric along with a codimension-one geodesic foliation of mixed type. 

In an upcoming paper \cite{geodfoliationsofdecomposable}, we will carry out the study of codimension-one geodesic foliations on closed Lorentz manifolds modeled on $\widetilde{\AdS}^{1,n}\times N$, where $N$ is a Riemannian manifold.

\subsection{Geometry of lightlike hypersurfaces}
A totally geodesic null hypersurface defines a trivial lamination of
$\AdS^{1,n}$. The theorem above implies that no such hypersurface can
descend to a compact hypersurface in a compact quotient
$\Gamma\backslash\AdS^{1,n}$, since it would then define a lamination
of the quotient. Equivalently, $\Gamma$ cannot act cocompactly on a
totally geodesic lightlike hypersurface. This obstruction is, at least
a priori, extrinsic: a group acting cocompactly on such a hypersurface
cannot act properly on the ambient space $\AdS^{1,n}$
(see \cite{zeghibAdS} for a proof).

This raises a natural question: does the obstruction persist if one
drops the requirement that the action is proper on the ambient space
and considers only the intrinsic geometry of the hypersurface?
We show that the answer is affirmative, except in low dimensions.
To formulate the problem more precisely, let $S$ be a connected
totally geodesic lightlike hypersurface in $\PAdS^{1,n}$.
It is preserved by a parabolic subgroup $\P_1\subset\PO(2,n)$
isomorphic to the identity component $\Sim^\circ(\R^{1,n-1})$
of the conformal group of Minkowski space $\R^{1,n-1}$.

The geometry $(\P_1,S)$ is remarkably rich and beautiful. It carries
 a lightlike structure whose
one-dimensional null foliation is transversely modeled on hyperbolic
space $\H^{n-1}$, together with a compatible  affine connection which is symmetric (i.e., with parallel curvature).


 In these terms, the intrinsic question amounts to
asking whether the geometry $(\P_1,S)$ admits compact models.
We give a complete answer in the case of complete structures.

\begin{theoremC}[cf.~\cite{epstein1984transversely}]
Let $S\subset\PAdS^{1,n}$ be a connected totally geodesic
lightlike hypersurface. The subgroups of $\P_1$ acting properly
and cocompactly on $S$ are classified as follows.

\begin{enumerate}

\item If $n\geq 5$, no such subgroup exists.

\item If $n=2$, the group $\P_1$ is isomorphic to
$\Aff(\R)\times\Aff(\R)$, where $\Aff(\R)$ denotes the affine
group of the real line, and $S$ identifies with the quotient of
this product by the diagonal subgroup.

Every subgroup $\Gamma\subset\P_1$ acting properly and cocompactly
on $S$ is a lattice in a product $A\times B$, where $A$ and $B$
are one-parameter subgroups of $\Aff(\R)$, one hyperbolic and the
other parabolic.
\item If $n=3$, then there is a unique, up to conjugacy, embedded copy of $\operatorname{Sol}\simeq \SO^{\operatorname{o}}(1,1)\ltimes \R^2$ in $\P_1$ that acts freely transitively on $S$. Compact quotients of $S$ correspond to lattices in $\operatorname{Sol}$.
\item If $n=4$, the group $\P_1$ contains a subgroup $G$ isomorphic
to $\Aff(\C)\times\Aff(\R)$, which we may naturally view as a
subgroup of $\Aut(\C)\times\Aut(\H^2)$.

A subgroup $\Gamma\subset\P_1$ acts properly and cocompactly on $S$
if and only if it is conjugate in $\P_1$ to a subgroup of $G$
acting properly and cocompactly on $\C\times\H^2$.

In particular, there is a natural correspondence between compact
quotients of $S$ and Inoue--Bombieri surfaces of type $S^0$.

\end{enumerate}
\end{theoremC}

A key ingredient in the proof of the nonexistence of compact
quotients in dimensions $n\geq 5$ is a theorem of D. Epstein
\cite{epstein1984transversely}, according to which every transversely
hyperbolic flow on a compact manifold of dimension at least five
is a Seifert fibration.

\subsection{Organisation of the paper}
In Section \ref{Sec_AdS}, we give a brief reminder on anti-de Sitter space, the finiteness of the level, and the classification of closed $\AdS^{1,2}$-manifolds. In Section \ref{Sec_Rig_Fol}, we give a description of rigid geodesic foliations of $\AdS^{1,2}$-manifolds. Section \ref{Sec_Sp}, is devoted to the proof of the rigidity of one-dimensional spacelike foliations. The argument is given in the general case of local foliations. In Section \ref{Sec_null}, we give two proofs of the rigidity of null foliations. The first works even in the finite volume case, and the second relies on the dynamics of admissible representations. In Section \ref{Sec_Time}, we recall the known results on timelike geodesic foliations and we complete the classification in the compact case. In Section \ref{Sec_mixed}, we complete the proof of Theorem A by proving that a geodesic foliation of a closed $\AdS^{1,2}$-manifold cannot have leaves of different causal types. Sections \ref{dynamics_O(2,n)} and \ref{section_lamination} are devoted to the proof of the lightlike case of Theorem B. The main ingredients are presented in Section \ref{dynamics_O(2,n)}. In Section \ref{section_lamination}, we start by proving that any codimension-one geodesic lightlike lamination is in fact a foliation. We then show that such foliations do not exist in dimension $>3$. In Section \ref{Codim_lamin_section}, we finish the proof of Theorem B, the timelike case is settled in the universal cover $\widetilde{\AdS}^{1,n}$, we then give a characterization of spacelike geodesic laminations in $\widetilde{\AdS}^{1,n}$ via closed totally ordered subsets of the ambient space, and we show non existence in the compact case. Lastly, Section \ref{Sec_quoti_light_hypsurf} is devoted to the proof of Theorem C.

\subsection{AI declaration}
No generative AI tool has been used in any stage of this work. All the mathematical arguments have been developed without the use of AI, and the manuscript has been
entirely human-written.
\color{black}
\section{Anti-de Sitter space}\label{Sec_AdS}
Let $q$ be a quadratic form on $\R^{2+n}$ of signature $(2,n)$. The anti-de Sitter spacetime $\AdS^{1,n}$ is defined as the $-1$-level of $q$ endowed with the induced (Lorentz) metric. The isometry group of $\AdS^{1,n}$ is therefore the orthogonal group $\O(2,n)$. The group $\O(2,n)$ contains $-\Id$ as a central element. It follows that $\PO(2,n)$ is the isometry group of the quotient $\PAdS^{1,n}=\{\pm\Id\}\backslash\AdS^{1,n}$. We call $\PAdS^{1,n}$ the \textit{projective} anti-de Sitter spacetime.

Both the projective and the quadric anti-de Sitter spaces have a natural conformal boundary, called the Einstein universe. To define it, identify $\PAdS^{1,n}$ (respectively $\AdS^{1,n}$) with its projection in the projective space $\mathbb{RP}^{n+1}$ (respectively in the space of rays $\S^{n+1}$). Its topological boundary in $\mathbb{RP}^{n+1}$ (respectively in $\S^{n+1}$) is the projectivisation  of the isotropic cone $C^{n+1}$ of $\R^{2,n}$. It is denoted $\Ein^n$ (respectively $\widehat{\Ein^n}$) and is called the Einstein universe. Notice that $\widehat{\Ein^n}$ is the double cover of $\Ein^n$ and that $\widehat{\Ein^n}$ is diffeomorphic to $\S^1\times\S^{n-1}$. Both $\Ein^n$ and $\widehat{\Ein^n}$ admit a natural conformal structure, preserved by the action of the isometry group. Indeed, notice that the restriction of $q$ on $C^{n+1}$ is degenerate exactly on the kernel of the projection map, and that the change of points in the fiber is by homotheties, hence conformal. This conformal structure is the one given by the metric $-dt^2+g_o$ on $\S^1\times \S^{n-1}$ (see \cite{Frances2002, Francesconfboundary, Barbotsurvey} for more details).

It will be helpful to consider the $\Z$-cover $\widetilde{\Ein^n}$ of $\Ein^n$ and $\widehat{\Ein^n}$ called the universal Einstein universe. Recall that $\widehat{\Ein^n}$ is diffeomorphic to $\S^1\times\S^{n-1}$, $\widetilde{\Ein^n}$ is identified with the $\Z$-cover along the $\S^1$ factor. It is therefore diffeomorphic to $\R\times \S^{n-1}$. Notice that when $n\geq 3$, this is the universal cover. Considering the deck transformation $\tau: (t,x)\in \widetilde{\Ein}^n \cong \R \times \S^{n-1} \mapsto (t+\pi, -x)$, we get $\Ein^n=\widetilde{\Ein}^n/<\tau>$ and $\widehat{\Ein}^n=\widetilde{\Ein}^n/<\delta>$, where $\delta=\tau^2$. The conformal structure lifts too and is invariant under the group of isometries of the universal cover $\widetilde{\AdS}^{1,n}$. Thus, $\widetilde{\Ein^n}$ is the conformal boundary of $\widetilde{\AdS}^{1,n}$. 

\subsection{Compact quotients and finiteness of the level}\label{subsection_finiteness_of_level}
 Let $M$ be a closed $\AdS^{1,n}$-manifoldi.e., a Lorentzian manifold of constant curvature $-1$. Such manifolds are geodesically complete by the work of Carrière and Klingler \cite{Carriere1989, Klingler1996}. In other words, $$M=\widetilde{\Gamma}\backslash \widetilde{\AdS}^{1,n} \ \ \text{where} \ \ \widetilde{\Gamma}\subset\widehat{\O}(2,n)=\Isom(\widetilde{\AdS}^{1,n})$$ is a discrete subgroup acting properly and cocompactly on $\widetilde{\AdS}^{1,n}$ (the group $\widehat{\O}(2,n)$ is a cyclic $\Z$-cover of $\O(2,n)$). 

 When $n\geq 3$ is odd,i.e., $\dim(\AdS^{1,n})$ is even, the Chern-Gauss-Bonnet formula \cite{Chern1963} states that the Euler
number of $M$ equals the volume, up to a non-trivial multiplicative constant. However, any closed Lorentzian manifold has zero Euler characteristic. Hence, compact anti-de Sitter manifolds exist only when $\dim(\AdS^{1,n})=n+1$ is odd (see \cite{Kulkarni1981}). 


The center of $\widehat{\O}(2,n)$, denoted $\mathcal{Z}$, is isomorphic to $\Z$. Let $\tau\in \mathcal{Z}$ be a generator (this is the same $\tau$ as in the definition of $\Ein^n$). We call the \textbf{level} of $M$ the smallest positive integer $k$ (possibly infinite) such that $\tau^k\in \widetilde{\Gamma}$. Equivalently, $k$ is the smallest integer such that the cover of $\AdS^{1,n}$ of degree $k$ is also a cover of $M$. We have the following.
\begin{theorem}[\cite{KulkarniRaymond, saleinthese} when $n=2$, \cite{zeghibAdS} for $n\ge4$]\label{finiteness_of_level}
    Let $M$ be a closed $\AdS^{1,n}$-manifold. Then $M$ has a finite level.
\end{theorem}

In other words, the projection of $\widetilde{\Gamma}$ to $\O(2,n)$ is discrete and acts properly on $\AdS^{1,n}$. Geometrically, this means that, up to finite cover and quotient, $M$ is actually a quotient of $\AdS^{1,n}$ (no need to use the universal cover). Thus, we may assume, up to finite cover and quotient, that $M=\Gamma \backslash\O(2,n)$.
For $n=2d\geq 4$, Zeghib \cite{zeghibAdS} proved that $\Gamma$ is either a lattice in $\U(1,d)$ or it is Zariski dense in $\O(2,n)$. In addition, he proved that the isometry group of $M$ is compact. Both results are not true in dimension $1+2$.

\subsection{The fundamental group of a closed \texorpdfstring{$\AdS^{1,2}$}{AdS{1,2}}-manifold} 

In dimension $1+2$, $\AdS^{1,2}$ (respectively $\PAdS^{1,2}$) can be identified with $\SL(2,\R)$ (respectively $\PSL(2,\R)$) endowed with the Killing form (up to a scalar). Indeed, consider $\sf{M}_{2\times 2}(\R)$, the space of $2\times2$ matrices along with the quadratic form $A\mapsto-\det(A)$ of signature $(2,2)$. Hence, $\sf{M}_{2\times 2}(\R)\cong \R^{2,2}$ and the $-1$-level can be identified with $\SL(2,\R)$. One can also check that the induced metric is a multiple of the Killing form. In particular, the connected component of the identity in the isometry group of $\AdS^{1,2}$ (respectively $\PAdS^{1,2}$) can be identified with $\SL(2,\R)\times \SL(2,\R)$ (respectively $\PSL(2,\R)\times\PSL(2,\R)$). It would be more convenient to work with the projective model, i.e., $\PSL(2,\R)$ in the following.

Let $M$ be a closed connected $\AdS^{1,2}$-manifold. The finiteness of level property implies, up to finite cover and quotient, that $M=\boldsymbol{\Gamma} \backslash\PSL(2,\R)$ where $\boldsymbol{\Gamma}\subset \PSL(2,\R)\times \PSL(2,\R)$ is a discrete subgroup acting freely, properly and cocompactly on $\PSL(2,\R)$ (See subsection \ref{finiteness_of_level}). We have a characterization of such groups: 

\begin{theorem}[\cite{KulkarniRaymond, saleinthese}]
    Up to finite index and up to switching factors, $\boldsymbol{\Gamma}$ has the following form
    $$ \boldsymbol{\Gamma}= \operatorname{Graph}(\Gamma, \rho)= \{(\gamma,\rho(\gamma)), \; \gamma\in\Gamma\} $$
    where $\Gamma\leq \PSL(2,\R)$ is a torsion-free cocompact  lattice, and $\rho$ is a representation of $\Gamma$ in $\PSL(2,\R)$.
\end{theorem}

This motivates the following definition.
\begin{definition}[\cite{saleinthese}]\label{Defadmissioble}
    Let $\Gamma \leq \PSL(2,\R)$ be a discrete subgroup. A representation $\rho: \Gamma \rightarrow\PSL(2,\R)$ is called $\Gamma$-admissible whenever the discrete group $$\boldsymbol{\Gamma}= \operatorname{Graph}(\Gamma, \rho)= \{(\gamma,\rho(\gamma)), \; \gamma\in\Gamma \}$$ acts properly discontinuously on $\PSL(2,\R)\cong\PAdS^{1,2}$. 
\end{definition}

The group $G=\PSL(2,\R)\times \PSO(2)\subset\PSL(2,\R)\times\PSL(2,\R)$ acts properly and transitively on $\AdS^{1,2}=\PSL(2,\R)$. It follows that any discrete subgroup $\boldsymbol{\Gamma}\subset G$ acts properly on $\AdS^{1,2}$. In other words, any representation $\rho:\Gamma\to \PSO(2)$ is $\Gamma$-admissible for any discrete subgroup $\Gamma\subset \PSL(2,\R)$.

If $\Gamma\subset G$ is a cocompact lattice, then the compact quotient $\Gamma\backslash\PSL(2,\R)$ is called \textbf{standard}. Ghys and Goldman constructed the first non-standard examples as deformations of the trivial representation \cite{Ghys1987, Goldman1985}. The first exotic examples, that is, those that are not deformation of a trivial representation, were given by Salein \cite{salein2000varietes}. 

A complete characterization of admissibility is provided by the following theorem.
\begin{theorem}[\cite{saleinthese, Kassel2009}]\label{admissiblecriterion}
 Let $\Gamma \leq \PSL(2,\R)$ be a torsion-free
cocompact lattice, and let $\rho:\Gamma\to\PSL(2,\R)$ be a representation.
The following conditions are equivalent:
\begin{enumerate}
    \item The representation $\rho$ is $\Gamma$-admissible.
    \item There exists a $\rho$-equivariant contracting map
    $f:\H^2\to\H^2$i.e., $\operatorname{Lip}(f)\leq \lambda<1$ and 
        $$f(\gamma x)=\rho(\gamma)f(x)
        \qquad
        \text{for all }\gamma\in\Gamma,\ x\in\H^2.$$
    
    \item There exists a constant $C\in[0,1)$ such that
    $$
        \ell(\rho(\gamma))\leq C\,\ell(\gamma)
        \qquad\text{for all }\gamma\in\Gamma,
    $$
    where
    $\ell(h)=\inf_{x\in\H^2}d(x,hx)$
    denotes the hyperbolic translation length.
\end{enumerate}
\end{theorem}

\begin{remark}\label{allpossiblerepresentations}
The specificity of dimension $3$ is the existence of all kinds of admissible representations. More precisely, in \cite{gueritaud2015compact, DeroinTholozan2016}, the authors prove that for any non-Fuchsian representation $\rho:\pi_1(\Sigma_g) \to \PSL(2,\R)$, for a closed surface $\Sigma$ of genus $g\geq 2$, there exists a Fuchsian representation $j: \pi_1(\Sigma_g) \to \PSL(2,\R)$ dominating it, i.e., $\{(j(\gamma),\rho(\gamma)), \; \gamma \in \pi_1(\Sigma_g)\}$ acts properly on $\PSL(2,\R)$.
\end{remark}

\section{Rigid geodesic foliations}\label{Sec_Rig_Fol}

Let $u_0\in\mathfrak{sl}(2,\R)$ be a fixed non-zero vector, and let $H_0=\exp(\R u_0)$ be the corresponding one-parameter subgroup in $\widetilde{\PSL}(2,\R)$. The collection
$$ \V=\{xH_0\mid x\in\widetilde{\PSL}(2,\R)\} $$
of left cosets of $H_0$ defines a one-dimensional geodesic foliation. That is, $\V$ is a left-invariant geodesic foliation obtained as the orbits of the (right-action) flow $\varphi_t(x)=x\exp(tu_0)$. The leaves of $\V$ are spacelike, timelike, or null if and only if $H_0$ is respectively hyperbolic, elliptic, or unipotent.

\begin{definition}
    A geodesic foliation on a compact $\AdS^{1,2}$-manifold $M$ is called \textbf{rigid} if its lift to $\widetilde{\PSL}(2,\R)$ is left-invariant.
\end{definition}

Since the deck transformations of the covering $\widetilde{\PSL}(2,\R)\to\PSL(2,\R)$ are central in $\widetilde{\PSL}(2,\R)$, any left- or right-invariant foliation on $\widetilde{\PSL}(2,\R)$ descends to a geodesic foliation of $\PSL(2,\R)$. Now, by finiteness of the level, up to finite cover and quotient, we can assume $M=\boldsymbol{\Gamma}\backslash\PSL(2,\R), $ where
$$ \boldsymbol{\Gamma} = \{(\gamma,\rho(\gamma))\mid\gamma\in\Gamma\} \subset \PSL(2,\R)\times\PSL(2,\R), $$
$\Gamma$ is a cocompact Fuchsian group, and $\rho:\Gamma\to\PSL(2,\R)$ is a representation dominated by $\Gamma$. 
Notice that if the image of $\rho$ lies in the normalizer of $exp(\R u_0)\subset \PSL(2,\R)$, then the associated foliation $\V$, defined by $u_0$, is invariant under $\boldsymbol{\Gamma}$, and hence descends to a geodesic foliation of the compact quotient $M$. In particular, when $\rho$ is Zariski-dense (see Remark \ref{allpossiblerepresentations}), $M$ does not admit rigid foliations.

\section{Spacelike geodesic foliations}\label{Sec_Sp}
In this section, we study foliations by spacelike geodesics defined on an open set of a closed $\AdS^{1,2}$-manifold.

\begin{theorem}\label{rigidityspacelike_foliation}
Let $M$ be a closed $\AdS^{1,2}$-manifold and $U\subset M$ be a non-empty open set. Let $\V$ be a foliation of $U$ by complete spacelike geodesics. Then $\V$ is the restriction to $U$ of a global rigid foliation of $M$ by spacelike geodesics. In particular, if the image of $\rho$ is not contained in a one-parameter hyperbolic subgroup, then $M$ does not have a spacelike geodesic foliation.

\end{theorem}

The strategy of the proof of Theorem \ref{rigidityspacelike_foliation} is to show that $X$, the unit spacelike vector field associated to $\V$, is a Killing field i.e., $\varphi_t$ is isometric. It follows that, up to finite cover and quotient, $\varphi_t$ is of the form $$(\mathcal{A}(t),\mathcal{B}(t))\subset \PSL(2,\R)\times \PSL(2,\R),$$ where $\mathcal{A}(t)$ and $\mathcal{B}(t)$ are one-parameter subgroups of $\PSL(2,\R)$. Consequently, $\boldsymbol{\Gamma}$ centralizes $(\mathcal{A}(t),\mathcal{B}(t))$. In particular, $\mathcal{A}(t)$ centralizes the lattice $\Gamma\subset\PSL(2,\R)$, and hence $\mathcal{A}(t)=\Id$ for all $t$. Moreover, $\mathcal{B}(t)=\exp(tX)$ centralizes $\rho(\Gamma)$. Thus $\rho(\Gamma)\subset\mathcal{B}(t)$.

\subsection{General facts} Let $(M,g)$ be a semi-Riemannian manifold and $\mathcal{V}$ be a one-dimensional geodesic foliation of $M$. Assume that $X\in \mathfrak{X}(M)$ is a non-vanishing vector field of constant norm and tangent to $\V$. We denote by $\varphi_t$ the flow of $X$. 
\begin{lemma}
    The flow $\varphi_t$ preserves the orthogonal distribution   $\mathcal{H}=X^\perp$, i.e., $$d_p\varphi_t(\mathcal{H}_p)=\mathcal{H}_{\varphi_p(t)}.$$
\end{lemma}
\begin{proof}
    The flow of $X$ preserves $\mathcal{H}$ if and only if $[X,Y]\in \mathcal{H}$ for all $Y$ tangent to $\mathcal{H}$. We have:
    \begin{align*}
          g( [X,Y], X) &= g(\nabla_X Y - \nabla_Y X , X) \\
          &=X. g(Y,X)-g(Y,\nabla_X X) - \frac{1}{2} Y. g(X,X) \\
          &=0.
    \end{align*}
Here we used the compatibility of the connection in the second line and the facts $g(Y,X)=0$, $g(X,X)=cte$, $\nabla_X X=0$ in the third.
    
\end{proof}

Let $U\subset M$, $\V$, $X$ be as in Theorem \ref{rigidityspacelike_foliation} and let $\varphi_t$ be the flow of $X$. Since $U$ is saturated by complete leaves of $\V$, then $\varphi_t$ is defined on $U$ for all time $t\in\R$. 

Since $X$ is spacelike, the restriction of the metric $g$ to $\mathcal{H}=X^\perp$ is Lorentzian. Since $X$ has constant norm, we have a well-defined endomorphism $$A: Y\in \mathcal{H}\mapsto \nabla_Y X\in \mathcal{H}.$$

\begin{lemma}\label{Kilcond}
The vector field $X$ is Killing if and only if the endomorphism $A$ is anti-symmetric, i.e., $g(A(Y),Z)+g(Y,A(Z))=0$ for all $Y,Z\in \mathcal{H}$.
\end{lemma}

\begin{proof}
For $Y,Z\in\mathcal{H}$, we have
$$ (\mathcal L_Xg)(Y,Z) = g(\nabla_YX,Z)+g(Y,\nabla_ZX) = g(A(Y),Z)+g(Y,A(Z)). $$
Moreover, $(\mathcal L_Xg)(X,X)=0 $ because $g(X,X)=1$, and for $Y\in\mathcal{H}$ we have 
$$ (\mathcal L_Xg)(X,Y) = g(\nabla_XX,Y)+g(X,\nabla_YX) = 0, $$
since $\nabla_XX=0$ and $\nabla_Y X\perp X$. Hence $\mathcal L_Xg=0$ if and only if $A|_{\mathcal{H}}$ is anti-symmetric.
\end{proof}

Recall that the Riemann curvature tensor is defined by
$$ R(X,Y)X = \nabla_X\nabla_YX - \nabla_Y\nabla_XX - \nabla_{[X,Y]}X. $$
Using $A(Y)=\nabla_YX$ and $\nabla_XX=0$, for $Y\in\mathcal{H}$ we get
$$ R(X,Y)X = \nabla_X(A(Y))-A(\nabla_XY)+A^2(Y) = (\nabla_XA)(Y)+A^2(Y). $$
Now, since $M$ has constant sectional curvature $-1$, the Riemann tensor has the special form
$$ R(X,Y)X = -\big(g(Y,X)X-g(X,X)Y\big) = Y. $$
Therefore, $A$ satisfies the Riccati equation (see \cite[Sec 3.2]{Rovenskii2000}): 
\begin{equation}\label{eq:Riccati}
\nabla_XA+A^2=\Id.
\end{equation}
\subsection{A volume growth argument}
A volume argument similar to the one in \cite[Prop 5.5]{Riemanniangeodesicmotionsnull}  gives the following
\begin{proposition}\label{Volumeprop}
At any point of $U$, we have $\tr(A)=0$ and $\det(A)=-1$. Therefore $A^2=\Id $.
\end{proposition}

\begin{proof}
For any $p\in U$, let $ \tau(p):=\tr(A_p)$ and $\delta(p)=\det(A_p)$ and consider the parallel transport $P_t:\mathcal{H}_p\to\mathcal{H}_{\varphi_t(p)}$ along the orbit of $p$. If $v\in\mathcal{H}_p$, then $J(t)=d\varphi_t(v)$ is a Jacobi field along the spacelike geodesic $t\mapsto\varphi_t(p)$, with
$J(0)=v$, $J'(0)=A_pv$. The Jacobi equation in curvature $-1$, implies $ J''-J=0$ and therefore
$$ P_t^{-1}d\varphi_t|_{\mathcal{H}_p} = \cosh(t)\Id+\sinh(t)A_p. $$

The Jacobian of $\varphi_t$ is given by
$$ \det(d\varphi_t) = \det\big(\cosh(t)\Id+\sinh(t)A\big) = \cosh^2(t)(1+\tanh(t)\tau+\tanh^2(t)\delta). $$
Since $\varphi_t$ is a diffeomorphism of $U$ and $\varphi_0=\Id$, its Jacobian is positive for all time $t$. Taking the limit to $\pm \infty$ we get
$$  \det(\Id+\tanh(t)A)\ge 0, \qquad \det(\Id-A)\geq0. $$

Since $U$ has finite volume and $\varphi_t(U)=U$, the change of variables formula gives
$$ \int_U\det(d\varphi_t)\,d\operatorname{vol} = \operatorname{Vol}(U) < +\infty $$
Using the formula for the Jacobian for $t$ and $-t$, we obtain
$$ \int_U\tau\,d\operatorname{vol}=0, \qquad \int_U\delta\,d\operatorname{vol}=-\operatorname{vol}(U). $$
Thus
$$ \int_U\det(\Id+A)\,d\operatorname{vol} = \int_U(1+\tau+\delta)\,d\operatorname{vol} = 0. $$
Since $\det(\Id+A)\geq0$, we get $\det(\Id+A)= 1+\tau +\delta=0$ and similarly, $\det(\Id-A)= 1-\tau +\delta=0$. Therefore $\tau=0$ and $\delta=-1$ on all $U$. Applying the Cayley--Hamilton theorem, we conclude that $A^2=\Id$.
\end{proof}

It follows from the proposition above that $A$ has two eigenlines $E^+:=\ker(A-\Id)$ and $ E^-:=\ker(A+\Id)$. By the Riccati equation \eqref{eq:Riccati}, we conclude that $ \nabla_XA=0$. Thus the two eigenlines $E^+$ and $E^-$ are preserved by the parallel transport along the orbits of $X$. We will now study the dynamics of $\varphi_t$.

\begin{lemma}\label{expansionlemma}
Along the orbits of $\varphi_t$, we have
$$ d\varphi_t|_{E^+}=e^tP_t, \qquad d\varphi_t|_{E^-}=e^{-t}P_t. $$
\end{lemma}

\begin{proof}
Let $p\in U$ and $0\neq v\in E^+_p$ and consider $\gamma(t)=\varphi_t(p)$. Let $\sigma:]-\varepsilon,\varepsilon[\to U$ be a smooth curve such that $\sigma(0)=p$ and $\sigma'(0)=v$. The map
$$ (s,t)\longmapsto\varphi_t(\sigma(s)) $$
is a geodesic variation. Hence $ J(t)=d\varphi_t(v)$ is a Jacobi field along $\gamma$. Since $E^+$ is invariant under both the parallel transport and the flow $\varphi_t$, we can write $J(t)=a(t)P_t(v)$. The Jacobi equation therefore gives $a''-a=0,$ with initial conditions $a(0)=1, \;a'(0)=1$. By construction $\nabla_XJ(0)=\nabla_vX=A(v)=v$. We conclude that
$ d\varphi_t(v)=e^tP_t(v).$ The proof for $E^-$ is identical.
\end{proof}
\begin{remark}
    Notice in particular that $\varphi_t$ preserves the volume.
\end{remark}

\subsection{Stable and unstable distributions}
One can easily see that $A$ is anti-symmetric if and only if $E^+$ and $E^-$ are the lightlike line distributions in $\mathcal{H}$. Consider the plane distributions
$$ \D^+=\R X\oplus E^+, \qquad \D^-=\R X\oplus E^-. $$

\begin{lemma}\label{integrableplanedistributionlemma}
The distributions $\D^+$ and $\D^-$ are integrable. 
\end{lemma}

\begin{proof}
Let $Y$ be a local section of $E^\pm$. We have by definition $\nabla_YX=\pm Y$. Moreover, by Proposition \ref{Volumeprop} $\nabla_X A=0$, thus, we get that $E^\pm$ is invariant by parallel transport along $X$ and in particular, we have  $\nabla_XY\in E^\pm$. Combining the two equations we get 
$$ [X,Y] = \nabla_XY-\nabla_YX \in E^\pm. $$
By Frobenius, $\D^\pm$ is integrable. 
\end{proof}

Suppose now that $E^+$ is not lightlike everywhere and let $U^+\subset U$ be a connected component of the locus on which $E^+$ is non-degenerate ($E^-$ will be treated similarly). Let $\gamma$ tangent to $E^\pm$ such that $\parallel \sigma'(s)\parallel = \varepsilon \in\{1,-1\}$. 
For $E^+$, the map $F(s,t):=\varphi_t(\sigma(s))$ parametrizes locally an integral surface of $\D^+$ and we have by Lemma \ref{expansionlemma}, 
$$ \langle \partial_s F,\partial_s F\rangle = \langle d\varphi_t(\sigma'(s)),d\varphi_t(\sigma'(s))\rangle  =\varepsilon e^{2t}, $$
Recall that parallel transport preserves the metric $\ip{}{}$. On the other hand, we have 
$$ \langle \partial_t F,\partial_t F\rangle= \langle X,X\rangle =1$$ 
Finally, since $E^+ \perp X$, we have $\langle \partial_t F,\partial_s F\rangle=0$. Thus, the induced metric by $F$ is
$$ dt^2+\varepsilon e^{2t}ds^2. $$
The same argument applied to $E^-$, we obtain
$$ dt^2+\varepsilon e^{-2t}ds^2. $$
Notice that the metrics above are the familiar metrics of $\H^2$ and $\AdS^2$ -depending on $\varepsilon$- in appropriate coordinates. Hence, the integral surfaces of $\D^\pm$ are intrinsically of constant curvature $-1$ and their signature depends on the causality of $E^\pm$.

Let $S$ be a nondegenerate integral surface of $\D^\pm$, recall that we assumed $E^\pm$ to be nondegenerate. Since the flow of $X$ is complete, we get that $S$ is foliated by the complete spacelike geodesics of $X$. We will now study its second fundamental form $II$. Let $Y$ be a local unit section of $E^\pm$, and let $N$ be a local unit normal to $S$ (unit here means $\pm1$). Since $X$ is geodesic i.e., $\nabla_X X=0$, we have by definition of the second fundamental form $ II(X,X)= 0$. Moreover, $\nabla_YX=\pm Y$ is tangent to $S$, hence $II(X,Y)=0$. Therefore $II$ is determined by
$$ K=II(Y,Y). $$
If $H$ denotes the mean curvature vector of $S$, then $H=\frac{\varepsilon}{2}K$. The vector $K$ can also be seen as the normal curvature of the integral curves of $E^\pm$. Indeed,
$$ \langle\nabla_YY,X\rangle = -\langle Y,\nabla_YX\rangle = \mp\varepsilon, $$
hence $\nabla_YY = \mp\varepsilon X+K$. Thus, $S$ is a developable surface foliated by the complete spacelike geodesics of $X$.

\subsection{Evolution of the mean curvature}
Using the exponential expansion and contraction along $E^\pm$, we get
\begin{proposition}\label{distributionistotgeod}
Every nondegenerate leaf of $\D^+$ or $\D^-$ is totally geodesic.
\end{proposition}

\begin{proof}
Let $S$ be such an integral surface. Using the same notations as before, we choose a local unit section $Y$ of $E^\pm$ which is parallel along the orbits of $X$ i.e., $\nabla_X Y=0$. Then we have $[X,Y]=\mp Y$. Since $M$ has constant curvature, we have 
$$ R(X,Y)Y=-\varepsilon X $$
Moreover, since $Y$ is unitary and orthogonal to $X$, we get by a simple computation
$$ \nabla_YY=\mp\varepsilon X+K, $$
where $K=II(Y,Y)$. Combining the two equations, we obtain
$$ \nabla_XK=\mp K. $$
thus, $K\in E^\mp$, and by Lemma \ref{expansionlemma}, along an orbit of $X$, $K$ is of the form $K_{\varphi_t(p)} = e^{\mp t}P_tK_p$. Writing this in terms of the mean curvature of $S$, we get $H_{\varphi_t(p)} = e^{\mp t}P_tH_p$. 
Recall that by Proposition \ref{Volumeprop}, the flow $\varphi_t$ preserves the volume on $U$ and since $U$ has finite volume, we can apply Poincaré recurrence theorem. Let $p$ be a recurrent point i.e., there exists a sequence $t_n\to+\infty$ such that $\varphi_{t_n}(p)\to p$. If we consider $E^+$, then the evolution of the mean curvature along the orbit of $p$ is given by
$$ |H(\varphi_{t_n}(p))| = e^{-t_n}|H(p)|. $$
By recurrence and continuity, the left hand side converges to $|H(p)|$ and thus $H(p)=0$. The same argument for $E^-$ works and thus $H$ vanishes at every recurrent point. Recall that recurrent points have full measure, hence by continuity, $H\equiv0$ and equivalently $K\equiv0$. Since the other components of the second fundamental form already vanish, we get $II\equiv0$, and we conclude that $S$ is totally geodesic.
\end{proof}

\subsection{The eigen-distributions are lightlike}
We are now ready to exclude the non-degenerate possibility.
\begin{proposition}\label{notspacelike}
The line distributions $E^+$ and $E^-$ are lightlike. 
\end{proposition}

\begin{proof}
Suppose, for instance, that $E^+$ is spacelike on an invariant connected open set $V$. By Proposition \ref{distributionistotgeod}, the integral surfaces of $\D^+$ in $V$ are spacelike totally geodesic surfaces, however they are complete only in the $X$ direction. 

Recall that a maximal spacelike totally geodesic surface in $\PAdS^{1,2}$ lifts to a hyperplane $ P_v=v^\perp\cap\AdS^{1,2}$ for $\langle v,v\rangle=-1$. Thus the space of spacelike totally geodesic complete surfaces in $\PAdS^{1,2}$ is naturally identified with $\PAdS^{1,2}$ itself. 

Since the flow preserves the volume, we can find at least one recurrent point $p\in V$ i.e., there exists a sequence $t_k\to+\infty$ such that $\varphi_{t_k}(p)\to p$. Let $S$ be the integral surface of $\D^+$ through $p$. Lift $p$ to $\widetilde{p}\in\PAdS^{1,2}$, and let $\widetilde S$ be the lift of $S$ through $\widetilde{p}$. Since $\widetilde S$ is totally geodesic, it is contained in a unique maximal spacelike totally geodesic surface $P_v$. Moreover, $S$ is saturated by the flow of $X$, hence all the points $\widetilde\varphi_{t_k}(\widetilde{p})$ belong to $P_v$.

By recurrence, there exist deck transformations $\gamma_k$ such that $ \gamma_k\widetilde\varphi_{t_k}(\widetilde{p}) \to \widetilde{p}$. Since $\D^+$ is invariant under the deck group, we get
$ \gamma_kP_v\to P_v$. Thus, by the duality above, $\gamma_kv\longrightarrow v$.

The elements $\gamma_k$ are distinct. Indeed, the lifted orbit $ t\longmapsto\widetilde\varphi_t(\widetilde{p}) $
is a complete spacelike geodesic in $\PAdS^{1,2}$ and escapes every compact set as $t\to+\infty$. We have therefore found infinitely many distinct elements $\gamma_k$ such that $\gamma_kv$ remains in a compact subset of $\PAdS^{1,2}$. This contradicts the proper discontinuity of the deck action on $\PAdS^{1,2}$. The same holds if $E^-$ is spacelike.

Suppose now that $E^+$, or respectively $E^-$, is timelike. We can apply exactly the same argument. Indeed, the space of Lorentzian totally geodesic complete surfaces is naturally identified with $ \PAdS_3^*=\{n\in\R^{2,2}\mid \langle n,n\rangle=1\}/\{\pm \Id\}$. It remains only to notice that the fundamental group acts properly on $\PAdS_3^*$. To see this, fix $\Gamma^{j,\rho}$ and identify $\R^{2,2}$ with $M_2(\R)$ with quadratic form $q(A)=-\det A$. If $r\in \GL(2,\R)$ satisfies $\det r=-1$, the identification $ g\to gr$
between $\PSL(2,\R)$ and $\PAdS_3^*$ conjugates the action of $\Gamma^{j,\rho}$ on $\AdS_3^*$ to the action of $\Gamma^{j,\bar\rho}$ on $\AdS_3$, where
$ \bar\rho(\gamma)=r\rho(\gamma)r^{-1}$. The representations $\rho$ and $\bar\rho$ have the same translation lengths. Hence $\bar\rho$ is dominated by $j$ whenever $\rho$ is, and therefore the action of $\Gamma^{j,\bar\rho}$ on $\AdS_3$ is proper. Thus the action on $\PAdS_3^*$ is proper. Applying the same recurrence argument as above, we thus get that the timelike case is also impossible. 

We conclude that $E^+$ and $E^-$ are lightlike. For $v\in E^+$, $w\in E^-$, we have a basis of eigenvectors for the shape operator $A$. We can easily see that $A$ is antisymmetric for $g$, thus, by Lemma \ref{Kilcond} $X$ is Killing.
\end{proof}

\subsection{Conclusion} We have shown that on the open subset $U\subset M$, the flow $\varphi_t$ is Killing with spacelike geodesic orbits. Let $\widetilde{U}$ denote the lift of $U$ to $\widetilde{\AdS}^{1,2}$. The flow $\varphi_t$ lifts to a $\widetilde\Gamma$-equivariant isometric flow $\widetilde{\varphi}_t$ on $\widetilde{U}$. In other words, there is a one-parameter subgroup $I_t$ that preserves $\widetilde{U}$ and commutes with the $\widetilde\Gamma$-action on $\widetilde{U}$. By analyticity, $I_t$ commutes with $\widetilde\Gamma$, i.e., $I_t$ centralizes $\widetilde\Gamma$.

By finiteness of the level, the projection of $\widetilde\Gamma$, denoted $\Gamma$, to $\PSL(2,\R)\times \PSL(2,\R)$ is discrete and acts properly and cocompactly on $\PSL(2,\R)$. Up to finite index, $\Gamma=\operatorname{Graph}(\rho)$ where $\rho:\Gamma_0\to \PSL(2,\R)$ is an admissible representation of a cocompact lattice $\Gamma_0\subset\PSL(2,\R)$ (as in def \ref{Defadmissioble}). Denote by $I_t^\prime$ the projection of $I_t$ to $\PSL(2,\R)\times \PSL(2,\R)$. We argue that $I_t^\prime$ is contained in the right factor $\PSL(2,\R)$. Indeed, $I_t^\prime$ commutes with $\Gamma$ and therefore its projection to the left factor commutes with $\Gamma_0$. But $\Gamma_0$ has trivial centralizer (a lattice is Zariski dense). It follows that $I_t^\prime=(\Id, \exp(tv))$ where $\exp(tv)\subset\PSL(2,\R)$ is a one-parameter subgroup.

We deduce that $\exp(tv)$ is a hyperbolic one-parameter subgroup since $I_t^\prime$ has spacelike geodesic orbits. Moreover, $\rho(\Gamma)$ centralizes $\exp(tv)$ because $\Gamma$ commutes with $I_t^\prime$. But, since $\exp(tv)$ is self-centralizing. It follows that $\rho(\Gamma_0)\subset\exp(tv)$.

This shows that the geodesic foliation on $U$ is obtained as the orbits of an isometric action on $M$ of a one-parameter group. Such flows are in particular Anosov (see \cite{Ghys1987} for more details).

\section{Null geodesic foliations }\label{Sec_null}
The aim of this section is to characterize all closed $\AdS^{1,2}$-manifolds foliated by lightlike geodesics. Let $\widetilde{\Gamma}\subset \Isom(\widetilde{\AdS}^{1,2})$ be a discrete subgroup acting freely and properly discontinuously on $\widetilde{\AdS}^{1,2}$. Put $M=\widetilde{\Gamma}\backslash\widetilde{\AdS}^{1,2}$. We have the following.

\begin{theorem}[\cite{Riemanniangeodesicmotionsnull}]
    A $C^0$-foliation of $\widetilde{\AdS}^{1,2}$ by lightlike geodesics corresponds to an inextendible causal curve of $\partial_\infty \widetilde{\AdS}^{1,2}=\R\times S^1$. Such a foliation is rigid if and only if its corresponding causal curve is a lightlike geodesic. 
\end{theorem}

\begin{theorem}\label{null_Geo_Foli_3D}
Let $M=\widetilde{\Gamma}\backslash\widetilde{\AdS}^{1,2}$ be a closed connected $\AdS^{1,2}$-manifold. A codimension-one lightlike totally geodesic foliation $\mathcal{F}$ is necessarily rigid.
\end{theorem}

\begin{proof}[First proof]
    Let $\tau$ be the generator of the center $\mathcal{Z}$ of $\widehat{\O}(2,2)$. If $\mathcal{F}$ is $\tau$-invariant, then it is automatically rigid. Indeed, $\mathcal{F}$ lifts to a $\tau$-invariant foliation of $\widetilde{\PSL}(2,\R)$, hence descends to a foliation of $\PSL(2,\R)$ and these are known to be rigid (see \cite[Cor.8.9]{Riemanniangeodesicmotionsnull}).

Suppose now that $\mathcal{F}$ is not $\tau$-invariant and denote $\mathcal{G}:=\tau(\F)$. This means that the region $$U=\{p\in M \;, \; \mathcal{F}_p \pitchfork \G_p \}$$ is non empty and open.

The open subset $U\subset \widetilde{\AdS}^3$ is clearly $\widetilde{\Gamma}$-invariant. For every $X\in U$, let $\mathcal{V}_x$ denote the spacelike geodesic through $p$ obtained by intersecting $\F_p$ with $\G_p$. The collection $\mathcal{V}$ of all such geodesics defines a $\widetilde{\Gamma}$-invariant foliation of $U$ by spacelike geodesics.



Consider a unit vector field $V$ on $U$ generating the foliation $\mathcal{V}$. such vector field has Lipschitz regularity (since both $\F$ and $\G$ do \cite{zeghibLipschitzregularity}). We denote by $\varphi_t$ its flow, and make the following remarks: 

\begin{itemize}
    \item The intersections of $V^\perp$ with $T\F$ and $T\G$, define two lightlike line distributions $E^+$ and $E^-$. 
    \item The flow $\varphi_t$ of $V$ preserves the distributions $E^+$ and $E^-$ (because it preserves $V^\perp$, $T\F$, and $T\G$). 
\end{itemize}

Consider now, a vector $w\in V^\perp$ at some point $p$. As seen before, the vector field $J(t)=d\varphi_t(w)$, defines a Jacobi field along the geodesic $(\varphi_t(p))_{t\in\R}$. The Jacobi equation in this case is given by $J^{\prime \prime}(t)=J(t)$, therefore, for $w\in E^+$ (respectively $w\in E^-$), $J(t)$ is given by $J(t)=(\alpha_+ e^t +\beta_+e^{-t})P_t(w)$ (respectively $J(t)=(\alpha_- e^t +\beta_-e^{-t})P_t(w)$). Now, given a measurable set $N\subset M$, its volume is finite since $M$ is compact. At the same time $\varphi_t(N)$ has finite volume. This implies by computation that we have either $$\alpha_+=\beta_-=1 \; \text{and} \; \alpha_-=\beta_+= 0$$
or 
$$\alpha_+=\beta_-=0 \; \text{and} \; \alpha_-=\beta_+= 1$$

In particular $\varphi_t$ preserves the volume. Considering $-t$ if necessary, this implies that all the leaves of $\G$ that intersect $\F$ are asymptotic to the same boundary point in $\Ein^2$. This contradicts the fact that $\G=\tau(\F)$ is a foliation. Therefore $U$ is empty, and $\F$ is rigid by $\tau$-invariance.

\end{proof}

\begin{proof}[Second proof]

By finiteness of levels, the projection $\Gamma$ of $\widetilde{\Gamma}$ to $\operatorname{PO}(2,2)$ acts properly cocompactly on $\PAdS^{1,2}$. Hence, by \ref{admissiblecriterion}, a finite index subgroup $\Gamma^\prime\subset\Gamma\cap \PSL(2,\R)\times \PSL(2,\R)$ is of the form 
$$\Gamma^\prime=\{(j(\gamma),\rho(\gamma)) \ \mid \ \gamma\in \pi_1(\Sigma_g)\}$$

where $j$ is Fuchsian and $\rho$ is $j$-admissible (in particular, non-Fuchsian).

The foliation $\F$ is $\tau^k$-invariant for some positive integer $k$ (also by finiteness of level). It follows that the projection of $\widetilde{\mathcal{C}}$, denoted $\mathcal{C}$, to $\Ein^{1,1}$ is an immersed closed causal curve where $\widetilde{\mathcal{C}}\subset \S^1\times\R$ is the ($\widetilde{\Gamma}$-invariant) inextendible causal curve corresponding to the foliation $\F$. We argue that $\mathcal{C}$ is a closed lightlike geodesic. Indeed, we distinguish two cases:

$\bullet$ $\rho$ is faithful. In this case the $\Gamma$-action on $\Ein^{1,1}$ is minimal and, consequently, there cannot be a $\Gamma$-invariant closed curve. First, let us show that $\rho(\pi(\Sigma_g))$ is dense in $\PSL(2,\R)$. Indeed, let $H$ denote the identity component of the topological closure $\overline{\rho(\pi(\Sigma_g))}$. Since $\rho$ is non-Fuchsian, then $H$ is not trivial. We distinguish three cases (up to conjugacy): $H=\SO(2)$, $H\subset\Aff^+(\R)$, or $H=\PSL(2,\R)$. We deduce that, respectively, either the normalizer of $H$ equals $\SO(2)$, or equals $\Aff^+(\R)$, or equal to $\PSL(2,\R)$. Consequently, $\rho(\pi(\Sigma_g))$ is solvable unless it is dense. Since $\rho$ is assumed to be faithful we get that $\rho(\pi(\Sigma_g))$ is dense.

Now, let $\gamma\in \pi_1(\Sigma_g)$ be a non-trivial element such that $\rho(\gamma)$ is elliptic (this is possible since $\rho(\pi(\Sigma_g))$ is dense). Since $\pi_1(\Sigma_g)$ is torsion-free, we obtain that $\rho(\gamma)$ is irrational. Let $\ell^+(j(\gamma))$ and $\ell^-(j(\gamma))$ be the attracting and repelling fixed points of $j(\gamma)$ when acting on $\S^1=\partial_\infty\H^2$. We have that for any $x\in \S^1$, different from $\ell^-(j(\gamma))$, and for any $y\in \S^1$ the orbit of $(x,y)$ under the positive iterates of $(j(\gamma),\rho(\gamma))$ accumulates around $\{\ell^+(j(\gamma))\}\times \S^1$.

For any $x_1,x_2\in \S^1$ we can find a conjugate $\gamma^\prime$ of $\gamma$ in $\pi_1(\Sigma_g)$ such that $\ell^+(j(\gamma^\prime))$ is arbitrarily close to $x_2$ and $x_1\neq \ell^-(j(\gamma^\prime))$. Since $\left\{\ell^+(j(\gamma^\prime))\right\}\times \S^1\subset \overline{\Gamma(x,y)}$ we deduce that $\S^1\times \S^1\subset \overline{\Gamma(x,y)}$. In other words, the $\Gamma$-action on $\S^1\times \S^1$ is minimal.

$\bullet$ $\rho$ is not faithful. Put $\Lambda=\ker \rho$. Since $\Lambda\subset\pi_1(\Sigma_g)$ is a non-trivial normal subgroup, the $j(\Lambda)$-action on $\S^1$ is minimal. We deduce that closure of the orbit of a point $(x,y)\in \S^1\times \S^1$, under the $\Gamma$-action, contains the factor $\S^1\times \{y\}$. Therefore, any closed $\Gamma$-invariant set is of the form $\S^1\times F$ where $F\subset\S^1$ is a closed $\rho(\pi_1(\Sigma_g))$-invariant set. We deduce that $\mathcal{C}=\S^1\times \{y\}$ where $y\in \S^1$ is a fixed point for $\rho(\pi_1(\Sigma_g))$.

\end{proof}

\begin{remark}
   The theorem above is true for the general case of geodesic laminations. In Theorem \ref{laminations}, we prove that any geodesic lightlike lamination is in fact a foliation and hence is rigid. 
\end{remark}

\section{Timelike geodesic foliations}\label{Sec_Time}
Recall that the natural projection  $\widetilde{\AdS}^{1,2}\to \PAdS^{1,2}$ induces a bijective correspondence between timelike geodesics. In particular, the space of timelike geodesics of $\widetilde{\AdS}^{1,2}$ can be identified with $\H^2 \times \H^2$. Indeed, the group $\PSL(2,\R)\times\PSL(2,\R)$ acts transitively by left and right multiplications on timelike geodesics, and the stabilizer of the geodesic $\{(g,g), \; g\in \PSO(2)\}$ is the maximal compact subgroup $\PSO(2)\times \PSO(2)$. Thus, the space of timelike geodesics is $$\PSL(2,\R)\times\PSL(2,\R)/\PSO(2)\times \PSO(2) = \H^2\times\H^2.$$ More precisely, a point $(x,y)\in \H^2\times \H^2$ corresponds to the geodesic $\{g\in \PSL(2,\R), \; g(y)=x\}$. A timelike geodesic foliation of $\AdS^{1,2}$ is therefore a surface in $\H^2 \times \H^2$. We have the following.

\begin{theorem}[cf. \cite{DancigerGueritaudKassel, sagman}]\label{timelike locus}
Let $\V$ be a geodesic foliation of $\widetilde{\AdS}^{1,2}$ and $U\subset\widetilde{\AdS}^{1,2}$ be a connected component of the timelike locus of $\V$, i.e., of the open subset where $\V$ is timelike. Assume that $U$ is non-empty. Then $\V|_U$ is determined by the graph of a distance-decreasing or distance-increasing map
$f:\H^2\longrightarrow \H^2$. Moreover, $U=\widetilde{\AdS}^{1,2}$ if and only if $g\circ f$ has a fixed point for all $g\in \PSL(2,\R)$.
\end{theorem}

Notice that the fixed point condition is necessary. It is automatically satisfied if $f$ is a contraction (by the Banach fixed point theorem). More precisely, a timelike geodesic $(x,y)\in \H^2\times\H^2$ passes through $g\in\PSL(2,\R)$ if and only if $x=g(y)$. 


Given $M:=\boldsymbol{\Gamma}\backslash \PSL(2,\R)$ a compact $\AdS^{1,2}$-manifold, where $\boldsymbol{\Gamma}=\operatorname{Graph}(\Gamma,\rho)$ for a cocompact Fuchsian group $\Gamma \leq \PSL(2,\R)$, and given a timelike geodesic foliation $\V_M$ of $M$. $\V_M$ lifts to a $\boldsymbol{\Gamma}$-invariant timelike geodesic foliation of $\PSL(2,\R)$. Applying the theorem above yields the following.
\begin{theorem}[cf. \cite{DancigerGueritaudKassel}]
    $\V_M$ is given by a $(\Gamma,\rho)$-equivariant and distance-decreasing (or increasing) map $f:\H^2 \rightarrow \H^2$ such that $g\circ f$ has a fixed point for any $g\in \PSL(2,\R)$. In particular, $M$ admits always a geodesic timelike foliation.
\end{theorem}

The last part of the theorem is automatically given by the admissibility criterion \ref{admissiblecriterion}. 
\begin{example}
    Take a smooth function $\varphi:\Gamma\backslash\H^2 \rightarrow \R$ such that $\max \mid d\varphi\mid = 1$ attained at a unique point $p$. Consider the lift $\widetilde{\varphi}:\H^2 \rightarrow \R$, and the map $f: (x,y)\in\H^2\mapsto (\widetilde{\varphi}(x,y),1)$. This is a distance-decreasing map with $Lip(f)=1$. Moreover, it is $\Gamma,\rho$-equivariant for the trivial representation $\rho$. 
\end{example}

The construction above gives a smooth $(\Gamma,\rho)$-equivariant distance-decreasing maps of $\H^2$ which is not a contraction. However, even in this case such maps still give global timelike foliations of $M$ (unlike $\AdS^{1,2}$). In particular, we have the following.
\begin{proposition}\label{rigidity-timelikefoliation}
    Let $\V$ be a geodesic foliation of $M$. If $\V$ has a timelike leaf, then, all of its leaves are timelike. That is, any $(\Gamma,\rho)$-equivariant and distance-decreasing map $f:\H^2 \rightarrow \H^2$ defines a global timelike geodesic foliation of $\AdS^{1,2}$.
\end{proposition}
\begin{proof}
Let $\widetilde{U}\subset \widetilde{\AdS}^{1,2}$ be a connected component of the timelike locus of $\widetilde{\V}$, the lift of $\V$. Then by Theorem \ref{timelike locus} the foliation $\widetilde{\V}|_{\widetilde{U}}$ is determined by the graph of a distance-decreasing (or increasing) $(\Gamma,\rho)$-equivariant map $f:\H^2\to\H^2$. We argue that $\widetilde{U}=\widetilde{\AdS}^{1,2}$, that is, $\pi(\widetilde{U})=M$ where $\pi$ is the covering projection. Assume by contradiction that $\pi(\widetilde{U})=U\neq M$. Let $x_n\in U$ be a sequence converging to $x\in \partial U$. Thus, the geodesic $\V_x$ through $x$ is necessarily lightlike and the sequence $\V_{x_n}$ of timelike geodesics converges to $\V_x$. Let $\widetilde{\alpha}_n\in \operatorname{Graph}(f)$ be a sequence representing $\V_{x_n}$ (i.e. $\pi(\widetilde{\alpha}_n)=\V_{x_n}$). Since the quotient $\boldsymbol{\Gamma}\backslash\operatorname{Graph}(f)$ is a compact surface, we deduce that there is $\gamma_n\in \boldsymbol{\Gamma}$ such that, up to subsequence, $\gamma_n\widetilde{\alpha}_n$ converges to $\alpha\in\operatorname{Graph}(f)$. Consequently, $\pi(\widetilde{\alpha}_n)=\pi(\gamma_n\widetilde{\alpha}_n)$ converges to the timelike geodesic $\pi(\alpha)$. This contradicts the fact that $\V_x$ is lightlike. We deduce that $U=M$.

\end{proof}

\begin{remark}[Convexity]
    Let $$
\operatorname{Lip}_{<1}(\H^2)
=
\left\{
f:\H^2\to \H^2 \;\middle|\;
d(f(x),f(y))<d(x,y),
\ \forall x,y\in \H^2,\ x\neq y
\right\}$$
denote the space of distance-decreasing maps. Given $f_0, f_1\in \operatorname{Lip}_{<1}(\H^2)$, we can define for any $t\in [0,1]$ their weighted barycenter $f_t$ as follows: for any $x\in\H^2$, $f_t(x)$ is the unique minimizer of $y\mapsto (1-t)d(y,f_0(x))+td(y,f_1(x))$.

Notice that by convexity of the distance function on $\H^2$ and since $\Gamma$ and $\rho(\Gamma)$ act by isometries on $\H^2$, the map $f_t$ is $(\Gamma,\rho)$-equivariant and distance-decreasing (see \cite[Lem 2.11]{GueritaudKassel2017}). This implies that the space $\operatorname{Lip}_{<1}^{\boldsymbol{\Gamma}}(\H^2)\subset\operatorname{Lip}_{<1}(\H^2)$ of $(\Gamma,\rho)$-equivariant distance decreasing maps is convex. In particular, the space of timelike geodesic foliations of $M$ is contractible.

Observe that if $f_0\in \operatorname{Lip}_{<1}(\H^2)$ is a Banach contraction, then for any $t\in[0,1)$, the map $f_t$ is also a Banach contraction. 
\end{remark}

\section{No mixed geodesic foliations}\label{Sec_mixed}
A mixed geodesic foliation is a foliation with leaves of different causal types. The anti-de Sitter space $\AdS^{1,2}$, admits various mixed geodesic foliations (see \cite{Riemanniangeodesicmotionsnull} for examples). This is however, not true in the compact case: 
\begin{proposition}
    Let $M$ be a closed $\AdS^{1,2}$-manifold. If $\V$ is a one-dimensional geodesic foliation of $M$ , then, the leaves of $\V$ have the same causal behavior (timelike or lightlike or spacelike).
\end{proposition}
\begin{proof}
If $\V$ contains a spacelike leaf, then by Theorem \ref{rigidityspacelike_foliation}, its spacelike locus is determined by a one-parameter group. In particular, the line field tangent to the foliation does not converge to the cone. Hence, by continuity, $\V$ is globally spacelike. 
Now suppose $\V$ contains a timelike leaf. Then by Proposition \ref{rigidity-timelikefoliation}, $\V$ is globally timelike. We conclude that $\V$ cannot be mixed.

\end{proof}
\begin{remark}
    Notice that this is not true in general, even on the flat Lorentz torus $\T^{1,2}=\R^{1,2}/\Z^3$. More precisely, write $\T^{1,2}$ as $\T^{1,1}\times\S^1$ and on each slice $\T^{1,1}\times\{z\}$ consider the geodesic foliation by parallel lines in the direction of $z$. This defines a one-dimensional geodesic foliation on $\T^{1,2}$ with spacelike, null and timelike leaves. Moreover, this foliation has non-closed leaves, and this is a necessary condition for the existence of a mixed geodesic foliation (see \cite[Cor.2.5]{MounoudSuhr2013} for a proof).
\end{remark}






\section{Some dynamics of \texorpdfstring{$\O(2, n)$}{O(2,n)}}
\label{dynamics_O(2,n)}

Let $\F$ be a codimension-one lightlike geodesic foliation of $\widetilde{\AdS}^{1,n}$. Recall that the image $\widetilde{\CC}=\Omega^-({\F})\subset\partial_\infty\widetilde{\AdS}^{1,n}=\R\times \S^{n-1}$ is an inextensible causal curve, where $\Omega^-$ is the map that associates to each (future-directed) lightlike geodesic hypersurface $S$, the past endpoint $\Omega^-({\ell})$ of the lightlike geodesics tangent to $S$. Conversely, given an inextensible causal curve  $\widetilde{\CC}\subset\R\times \S^{n-1}$, the collection $\Omega^{-1}(\widetilde{\CC})$ defines a codimension-one lightlike geodesic foliation of $\widetilde{\AdS}^{1,n}$ (see \cite[Section 8]{Riemanniangeodesicmotionsnull} for more details).

Let $\widetilde{\CC}$ be an inextensible causal curve in $\partial_\infty\widetilde{\AdS}^{1,n}$. If the curve $\widetilde{\CC}$ is invariant under a subgroup $\widetilde{\Gamma}$ of $\widetilde{\O(2, n)}$ acting geometrically on $\widetilde{\AdS}^{1,n}$, it defines a codimension-one geodesic lightlike foliation on the quotient $\widetilde{\Gamma}\backslash\AdS^{1,n}$. In the next section we will prove that this is not possible when $n\ge 4$. To do so, we will need two useful facts:

 \subsection{Finiteness of volume}
 Given an isotropic line $\ell$ in $\R^{2,n}$, we denote by $(H_t)$ the set of planes containing $\ell$. The intersections $H_t\cap\AdS^{1,n}$ form a one-dimensional geodesic foliation of $\AdS^{1,n}$. Moreover, in the region $\AdS^{1,n}\setminus \ell^\perp$ this is a spacelike geodesic foliation, generated by a unit vector field $X$. We make the following remarks (see \cite{Klingler1996,Frances_Coarse_perspective} for more details): 
 \begin{itemize}
     \item $X$ is invariant under the stabilizer $\P_1$ of $\ell$ in $\SO(2,n)$. Moreover, since $\P_1$ acts transitively on each component $U_{\pm}$ of $\AdS^{1,n}\setminus \ell^\perp$, the vector field $X$ has constant divergence.
     \item Up to changing the orientation of $X$, we can assume that $X(p)-p\in \ell$, for all $p\in U_+$. Now, for each $v\in X(p)^\perp$, $D_vX(p)-v\in\ell$. On the other hand, since $X$ has unit norm $D_vX(p)-v\in X(p)^\perp$. Thus, since $X$ is not orthogonal to $\ell$, we get $D_vX=v$. We conclude that $div(X)=n$.
 \end{itemize}

We can now state a first useful fact:

 \begin{proposition}\label{regions_ vector_field} Let $p, q \in \widetilde{\Ein^n}$ be causally related, say $p \leq q$. 
 Let $G_{p, q}$ be the subgroup of $\widetilde{\O(1, n)}$ fixing $p$ and $ q$,  
 and  $\Omega = \Omega_{p, q}$ be the   open region in $\widetilde{\AdS}^{1,n}$ delimited by the two geodesic hypersurfaces determined by $p$ and $q$. 
 
Then there is no discrete subgroup $\Lambda \subset  G_{p, q}$ acting properly and having finite covolume.
 
 \end{proposition}
 
 \begin{proof}
 
 ${}$ Let $\ell$ be the isotropic line representing $p$, and consider the intersection of $\Omega$ with the component $U_+$ of $\AdS^{1,n}\setminus \ell^\perp$, since $G_{p,q}\subset Stab(\ell)$, the restriction of $X$ on $\Omega$ is an $G_{p,q}$ invariant vector field of divergence $n$. Therefore, $X$ descends to any quotient of $\Omega$. Now, if $\Omega$ is preserved by the upward flow of $X$, which expands the volume, then its quotient cannot have a finite volume. It remains now to prove that the regions considered in the proposition contain open subsets invariant under the flow of $X$. 
 
 $\bullet$ If $q = \tau (p)$. then $\tau(p)$ is also equal to $\ell$ and the region $\Omega$ identifies with one of the components of $\AdS^{1,n}\setminus \ell^\perp$ which are clearly invariant under the flow of $X$.

 $\bullet$ If $q$ lies on the lightlike geodesic between $p$ and $\tau(p)$, then the stabilizer of $p$ and $q$ is contained in the stabilizer of $p$ and the region $\Omega_{p,q}$ is contained in $\Omega_{p,\tau(p)}$. Moreover, since $p$ and $q$ are orthogonal, any plane containing $\ell_p$ and intersecting $\ell_q^\perp$ lies entirely in $\ell_q^\perp$. Hence, $\Omega$ is invariant under the flow of $X$.

 $\bullet$ If $q$ is timelike related to $p$, then we can find $r$ sufficiently close to $p$ which is lightlike related to $p$. In particular, $\Omega_{p,r}\subset\Omega_{p,q}$. Since, $G_{p,q}$ preserves $\Omega_{p,q}$, the open set $\bigcup_{g\in G_{p,q}} g(\Omega_{p,r})$ is included in $\Omega_{p,q}$ and is $G_{p,q}$-invariant. Hence, it is invariant under the flow of $X$.


 \end{proof}

 \subsection{Individual dynamics}
 We will need in the following to consider the dynamics of proximal elements of $\O(2,n)$.
 \begin{definition}
     An element $A\in \O(2,n)$ is called  proximal if its biggest eigenvalue $\lambda$ (in modulus) is simple. In particular, $\mid \lambda\mid >1$. 
 \end{definition}
 
 We now have the following useful fact:
 \begin{proposition} \label{null_segment} Let $\widetilde{\CC}$ be a maximal  causal curve in $\widetilde{\Ein}$. Assume that $\widetilde{\CC}$ 
 contains two points $p, q$ whose projections in $\Ein$ are distinct and orthogonal.
 Assume that $\A\in\widetilde{\O(2,n)}$ preserves $\CC$, fixes $p$ and $q$ and projects onto a proximal element $A\in \O(2,n)$. Then, $\widetilde{\CC}$ contains a null segment at $p$ or $q$.

 \end{proposition}

 \begin{proof}
 
Suppose by contradiction that $\widetilde{\CC}$ contains
no null segment at either $p$ or $q$. Since the projections of $p$ and $q$ are orthogonal and distinct, we can choose a lift $p_0=\tau^k(p)$ such that $q$ belongs to the upper boundary of the Minkowski patch $M$ with lower vertex $p_0$. We have in particular
$$
\A(p_0)=p_0,\qquad \A(\CC)=\CC.
$$

In block form, $\A$ and its action on Minkowski space are given by
\[
A=\begin{pmatrix}
\lambda & a_1 & \cdots & a_n & \delta\\
0 & & & & a'_1\\
\vdots & & B & & \vdots\\
0 & & & & a'_n\\
0 & 0 & \cdots & 0 & \lambda^{-1}
\end{pmatrix},
\qquad
\A(y)=\lambda B(y)+\vec u.   \,
\]

Recall that $A$ is proximal. Since the projections of $p$ and $q$ are fixed by $A$ and orthogonal, up to exchanging $p$ and $q$ we can assume that $\lambda$ is the dominant eigenvalue. We will prove that $\widetilde{\CC}$ leaves the Minkowski patch through the vertex opposite
$p_0$, namely $\tau^2(p_0)$, where $\tau$ generates the center of $\widetilde{\O(2,n)}$.

\begin{center}
\definecolor{patchcurve}{RGB}{208,2,27}
\begin{tikzpicture}[
    x=1cm, y=1cm, line cap=round, line join=round,
    leaf/.style={draw=black!48, line width=0.48pt,
                 dash pattern=on 3pt off 2.4pt},
    causal/.style={draw=patchcurve, line width=1.65pt},
    every node/.style={inner sep=2pt}
]
 
  \coordinate (p) at (0,-3);
  \coordinate (t) at (0, 3);
  \coordinate (l) at (-3,0);
  \coordinate (r) at ( 3,0);

  \foreach \c in {-2,-1,0,2}{
    \draw[leaf] ({-(3+\c)/2},{(\c-3)/2})
             -- ({ (3-\c)/2},{(\c+3)/2});
  }
  \draw[line width=0.8pt] (p) -- (r) -- (t) -- (l) -- cycle;

  \coordinate (q)  at ( 1, 2);
  \coordinate (qq) at (-2,-1);
  \draw[line width=0.95pt] (qq) -- (q)
      node[pos=0.38,above left,inner sep=0pt] {$H_0$};

  \draw[causal] (p)
      .. controls (-0.04,-2.02) and (-0.19,-1.22) .. (0,-0.50)
      .. controls ( 0.19, 0.22) and ( 0.78, 1.17) .. (q);
  \node[text=patchcurve] at (0.57,0.07) {$\widetilde{\mathcal C}$};

  \fill (p)  circle (1.35pt) node[below=2pt]       {$p_0$};
  \fill (t)  circle (1.35pt) node[above=2pt]       {$\tau^2(p_0)$};
  \fill (r)  circle (1.35pt) node[right=2pt]       {$\tau(p_0)$};
  \fill (q)  circle (1.55pt) node[above right=1pt] {$p'_0$};
  \fill (qq) circle (1.55pt) node[below left=1pt]  {$p''_0$};
\end{tikzpicture}
\end{center}

Suppose that $\widetilde{\CC}$ leaves the patch at $p'_0$, and let 
$p''_0=\tau^{-1}(p'_0)$. The point $p'_0$ is fixed by $\A$. Thus $A$ fixes two orthogonal
isotropic directions, $[e_0]$ and $[e_1]$. These directions determine a foliation $\HH$ by lightlike affine hyperplanes. Its leaf space is naturally identified with the photon
determined by $p_0$ and $p'_0$. The points $p'_0$ and $p''_0$ lie on
the boundary of an $\HH$-leaf $H_0$, and moreover, $H_0$ is fixed by $\widetilde{A}$.

Now, the map $\A$ has a unique attracting fixed point $p_1$ in the Minkowski patch. Now, both the curve $\CC$ and the $\HH$-leaf must contain this fixed point (since they are both invariant under $\widetilde{A}$). However, this gives a contradiction, since $\widetilde{\CC}$ does not intersect $H_0$ in the patch.


 
 

 \end{proof}

\section{Lightlike geodesic laminations}\label{section_lamination}

In this section, we consider codimension-one lightlike laminations. This is the most challenging part of Theorem B. The remaining cases, are treated in the following section.

\subsection{Laminations are foliations}
Let $M=\widetilde{\Gamma}\backslash\widetilde{\AdS}^{1,n}$ be a closed $\AdS^{1,n}$-manifold. Recall that a codimension-one lightlike geodesic lamination of $M$ corresponds to a $\widetilde{\Gamma}$-invariant closed totally ordered set $\widetilde{\mathcal{C}}$ in the Einstein boundary $\widetilde{\Ein^n}$. We have the following.
 \begin{theorem} \label{laminations} A lightlike lamination is in fact a foliation, i.e., it has full support in $M$.

 \end{theorem}

 \begin{proof}
 
  A  (locally) totally ordered  closed set in a Lorentz manifold,  naturally (locally) embeds in $\R$, by means of any (local) time function. 
  
   Assuming everything is oriented, one defines left- and right-isolated points. If $\widetilde{\CC}$  is not a curve, it must contain a pair
 $p \leq q$ of left- and right-isolated points. Let $\Omega = \Omega_{p, q}$ be the region defined in Proposition \ref{regions_ vector_field}. Clearly, if 
 $f \in \widetilde{\Gamma}$, $f(p), f(q)$ are either in the future of $q$ or in the past of $p$, unless $f(p) = p, f(q) = q$. It follows that 
 either 
 $f (\Omega) \cap \Omega = \emptyset$, 
 or $f(\Omega) = \Omega$.  Let $\Lambda$ be the subgroup of elements of $\widetilde{\Gamma}$ preserving $\Omega$. Then
 $\Omega / \Lambda$ embeds in $M$, and hence has finite volume. This is impossible by Proposition \ref{regions_ vector_field}.

 \end{proof}
\begin{remark}
    Notice that Proposition \ref{regions_ vector_field} is stated in the finite-volume case. Thus, Theorem \ref{laminations} is true for complete finite-volume $\AdS$-manifolds.
\end{remark}

We can therefore restrict ourselves to geodesic foliations. Fix $M=\widetilde{\Gamma}\backslash\widetilde{\AdS}^{1,n}$ be a closed $\AdS^{1,n}$-manifold of dimension $\geq 5$ and let $\F$ be a codimension-one lightlike geodesic foliation of $M$. Recall that $\F$ is given by a $\widetilde{\Gamma}$-invariant inextendible causal curve $\widetilde{\mathcal{C}}\subset \widetilde{\Ein^n}$. We will prove the following.
\begin{theorem}\label{Codim_lightlike}
    If $\dim M>3$, then $M$ does not admit a codimension-one lightlike foliation.
\end{theorem}

Dimension $3$ was studied in section \ref{null_Geo_Foli_3D}. 

Recall that by the work of Zeghib \cite{zeghibAdS}, the projection $\Gamma$ of $\widetilde{\Gamma}$ into $\O(2,n)$ satisfies the following alternative: 

 $\bullet$ $\Gamma$ is a cocompact lattice in $\U(1,d)$.

 $\bullet$ $\Gamma$ is Zariski dense in $\SO(2,n)$.

We will give a different proof for each case.
\subsection{The lattice case}
Assume that $M=\Gamma\backslash \AdS^{1,2d}$, where $\Gamma$ is a compact lattice in $\U(1,d)$. Recall that the Einstein universe $\Ein^{2d}$ is the projectivisation of the isotropic cone of $\R^{2,2d}$. Now identify $\R^{2,2d}$ with $\C^{1,d}$ and consider the complex projectivisation of the lightcone $\partial_\infty \H_\C^{d}$ which is known to be diffeomorphic to $ \S^{2d-1}$. In particular, we get a $\U(1,d)$-invariant fibration 
$$ \pi: [v]_\R \in \Ein^{2d}\rightarrow [v]_\C\in  \partial_\infty \H_\C^{d}\cong \S^{2d-1}  $$

We have the following.
\begin{proposition}
    There is no causal curve $\CC$ in $\Ein^{2d}$ which is $\Gamma$-invariant. In particular, $M$ does not admit a codimension-one geodesic lightlike foliation.
\end{proposition}
\begin{proof}
    The projection $\pi(\CC)$ is a $\Gamma$-invariant closed set. However, since $\Gamma$ is a cocompact lattice, its action on $\partial_\infty \H_\C^{d}\cong \S^{2d-1}$ is minimal and hence $\pi(\CC)=\S^{2d-1}$. This is impossible since $\CC$ is a causal curve and hence admits a Lipschitz parametrization \cite{zeghibLipschitzregularity}.
\end{proof}

\subsection{The Zariski-dense case}
Let $M=\widetilde{\Gamma}\backslash\widetilde{\AdS}^{1,n}$ be a closed $\AdS^{1,n}$-manifold, we assume now that the projection $\Gamma$ of $\widetilde{\Gamma}$ in $\SO(2,n)$ is Zariski dense. We want to prove that $\widetilde{\Gamma}$ cannot preserve a maximal causal curve $\widetilde{\CC}$ in $\widetilde{\Ein}^n$.
Before proceeding to the proof, we recall the following fact:
\begin{fact}
    $\widetilde{\mathcal{C}}$ cannot be a lightlike geodesic.
\end{fact}
It was proven in \cite{zeghibAdS}, that $\widetilde{\Gamma}$ cannot preserve a lightlike geodesic. 
\par 

We will show now that that the action of $\Gamma$ on $\CC\cong\S^1$, the projection of $\widetilde{\CC}$ in $\Ein^n$, is a discrete convergence group action. Recall that $\CC$ is a closed curve by finiteness of the level. The contradiction is therefore obtained by a cohomological dimension argument.

 \subsubsection{Minimality of the $\widetilde{\Gamma}$-action on $\widetilde{\CC}$} Let $p \in \widetilde{\CC}$, and let $X $ be the closure of 
 $\widetilde{\Gamma}(p)$. This is a $ \widetilde{\Gamma}$-invariant lamination. By Theorem \ref{laminations}, $X = \widetilde{\CC}$.

 \subsubsection{No self-intersection in \texorpdfstring{$\Ein$}{Ein}}  Consider $\tau (\widetilde{\CC}) \cap \widetilde{\CC}$. If non-empty, this intersection is a lamination, and hence $\tau (\widetilde{\CC}) =
 \widetilde{\CC}$ and the curve is a lightlike geodesic (see \cite{Riemanniangeodesicmotionsnull} for details). Recall that $\widetilde{\CC}$ has no self-intersection. Therefore, its projection $\CC$ to the projective space $\Ein^{1, n-1}$ also has no self-intersection.

  \subsubsection{Orthogonality}

  Assume that $ {\mathcal C}   $ (the projection of $\widetilde{\CC}$ in $\Ein$) is not a global null geodesic, but  there exist orthogonal points $u, v \in \CC$. They cannot be close, since $\CC$ contains no null segment by the minimality of the $\Gamma$-action. 
 
 Consider $R = \{(u, v) \in \CC \times \CC / u \perp v, u \neq v\}$.  Observe that if $v  $ is distinct from $u$ and orthogonal to $u$, then $v$ cannot be close to $u$. Otherwise, $\CC$ would contain  the local photon arc joining  $u$ and $v$. Also, if $v^\prime \in \CC$ is orthogonal to $u$, then $v^\prime$ cannot be close to $v$ since two close vectors in the light cone of a point are not causally related. It follows that $R$ is closed and the fibers of the first projection $R \to \CC$ are finite. Since $R$ is $\Gamma$-invariant, its projection is also $\Gamma$-invariant. It is compact and hence equals $\CC$. 
 
 In fact, distinct points in each fibre are uniformly separated. By minimality of the $\Gamma$-action on $\CC$, it follows that all fibres have the same cardinality $d$ and the projection is a covering.

 Let $u$ be fixed by some proximal element $A \in \Gamma$ (such an element exists since $\Gamma$ is Zariski dense in $\SO(2,n)$, see \cite[Lemma~5.23]{BQ16} for more details). Then, we are in a position to apply Proposition \ref{null_segment}, and conclude that $\mathcal C$ contains a null segment, which is a contradiction.

 \subsubsection{Convergence action} The curve $\widetilde{\CC}$ projects to a closed embedded curve $\CC\cong\S^1$. Moreover, $\CC$ is invariant under the action of $\Gamma$ -projection of $\widetilde{\Gamma}$ into $\O(2,n)$-. Consider $a,b,c \in \CC$ three distinct points. Recall, that they are not orthogonal, hence, they span a $3$-dimensional non degenerate $3$-subspace $H$ in $\R^{2,n}$ and necessarily, $H\cap \AdS^{1,n}$ is non empty. Since the action of $\Gamma$ on $\CC$ is proper, this implies that the map $\Gamma \rightarrow Homeo(\CC)\cong Homeo(\S^1)$ is injective. We will now prove the following; 
 \begin{proposition}
     The action of $\Gamma$ on $\CC\cong \S^1$ is a discrete convergence group action.
 \end{proposition}

 \begin{proof}
     Recall that $\CC$ is not geodesic. Suppose that the action is not a convergence action. Then, there exist three distinct points $a,b,c$ in $\CC$ and a sequence $\gamma_n$ in $\Gamma$ such that -up to subsequence-, $a_n:=\gamma_n.a$, $b_n:=\gamma_n.b$ and $c_n:=\gamma_n.c$ converge to three distinct points $a_\infty,b_\infty,c_\infty$. Since all points are distinct and are two by two non-orthogonal (in $\R^{2,n})$, we get that for all $n\in\mathbb{N}\cup\{\infty\}$, the subspace $H_n$ spanned by $a_n,b_n,c_n$ is non degenerate and therefore $H_n\cap\AdS\neq\emptyset$. Since $H_n$ converges to $H_\infty$, we could assume up to composing the $\gamma_n$'s with elements in a compact subset in $\O(2,n)$ that $H_n=H_\infty$ for all $n$ and $\gamma_n$ preserves $H_\infty$, the action of $\gamma_n$ on the projectivisation of the null cone of $H_\infty$ corresponds to the usual action of $\PSL(2,\R)$ on $\S^1$, which is a convergence action, hence $\gamma_n$ converges to an element in the orthogonal group of $H_\infty$, which contradicts the properness of the action of $\gamma_n$ on $H_\infty\cap \AdS$. By the same argument, we conclude that the action of $\Gamma$ on $\CC$ is a discrete convergence group action.
  \end{proof}

 \subsubsection{Proof of Theorem \ref{Codim_lightlike}}
 
 $\CC$ is homeomorphic to the circle and the action of $\Gamma$ on $\CC$ is a discrete convergence group action. By the circle convergence group theorem of Tukia, Gabai, and
Casson--Jungreis \cite{Tukia1988,Gabai1992,CassonJungreis1994},
the action of $\Gamma$ on $\CC\cong \S^1$ is topologically conjugate to the boundary action of a cocompact Fuchsian group. In particular, $\Gamma$ is virtually
a closed surface group and has virtual cohomological dimension $2$. This contradicts the fact that $\Gamma$ acts properly discontinuously and cocompactly on $\AdS^{1,n}$ whenever $n>2$. The $3$-dimensional case has been studied separately in \ref{null_Geo_Foli_3D}.

\section{Codimension-one geodesic laminations}\label{Codim_lamin_section}

Let $M=\widetilde{\Gamma}\backslash \widetilde{\AdS}^{1,n}$ be a closed manifold. Theorem \ref{laminations} states that any codimension-one lightlike geodesic lamination is in fact a foliation. We get immediately the following. 
\begin{corollary}
    $M$ does not admit a codimension-one geodesic foliation with leaves of mixed causal types.
\end{corollary}

\begin{proof}
    Suppose that $\F$ is such a foliation. Then by continuity, it necessarily admits lightlike leaves. Considering the lightlike leaves only, we get a lightlike geodesic lamination which by Theorem \ref{laminations} is necessarily a foliation. Hence, $\F$ is a lightlike foliation and in particular is not mixed.
\end{proof}
 
We will now focus on the general case of laminations. Our goal is to prove the following

\begin{theorem}
    Let $\L$ be a codimension-one geodesic lamination of $M$. Then $\L$ is a lightlike foliation and $M$ is of dimension $3$.
\end{theorem}

\subsection{Timelike leaves}
This is the most rigid case. In fact, one can work directly on $\AdS^{1,n}$ or its universal cover. We have the following fact.
\begin{fact}\label{intersection_timelike}
    Let $S_u$ and $S_v$ be two complete totally geodesic timelike, i.e., Lorentzian hypersurfaces in $\widetilde{\AdS}^{1,n}$. Then $S_u\cap S_v \neq \emptyset$.
\end{fact}

\begin{proof}
We restrict ourselves to the quadric $\AdS^{1,n}$, since the preimage in of a timelike geodesic hypersurface in $\AdS^{1,n}$ by the covering $\widetilde{\AdS}^{1,n}\to \AdS^{1,n}$ is connected (since it contains a closed timelike geodesic).

By definition, $S_u=u^\perp \cap\AdS^{1,n}$ and $S_v=v^\perp \cap\AdS^{1,n}$ for some vectors $u$ and $v$ of norm $1$. The intersection $u^\perp \cap v^\perp $ contains necessarily a timelike vector since $span(u,v)$ is not negative definite.  Therefore $S_u\cap S_v = u^\perp \cap v^\perp \cap \AdS^{1,n} \neq \emptyset$.
\end{proof}

Thus any geodesic lamination of $\widetilde{\AdS}^{1,n}$ contains at most one timelike leaf. In the compact case, one has the following.
\begin{proposition}\label{Timelike_laminations}
    Let $\mathcal{L}$ be a codimension-one geodesic lamination of $M$. Then $\mathcal{L}$ does not admit a timelike leaf.
\end{proposition}
\begin{proof}
    By the fact \ref{intersection_timelike}, $\mathcal{L}$ contains at most one timelike leaf. If such a leaf $L_0$ exists, then it is closed and hence compact. This would give a closed even-dimensional $\AdS^{1,n-1}$-manifold, which are known to not exist (see Section $2$).
\end{proof}

\subsection{Spacelike leaves}

Combining Theorem \ref{laminations} and Proposition $\ref{Timelike_laminations}$, we deduce that if a geodesic lamination $\mathcal{L}$ of $M$ has a spacelike leaf, then all of its leaves are spacelike. Indeed, $\mathcal{L}$ can not contain a timelike leaf, and the support of lightlike leaves if non empty is all of $M$. Hence, it remains to study codimension-one spacelike geodesic laminations of $M$. In this section, we will prove the following.
\begin{theorem}\label{Codim_spacelike_lamin}
    Let $M=\widetilde{\Gamma}\backslash\widetilde{\AdS}^{1,n}$ be a closed $\AdS$-manifold. Then $M$ does not admit a codimension-one spacelike geodesic lamination.
\end{theorem}
\subsubsection{Duality}
Given a Lorentzian hyperplane $H\subset\R^{2,n}$ i.e., image of $\R^{1,n}$ by an element of $\O(2,n)$. The intersection $H\cap \AdS^{1,n}$ consists of two complete totally geodesic spacelike hypersurfaces (two copies of $\H^n$. Hence, in $\PAdS^{1,n}$, $H$ defines a unique connected complete totally geodesic spacelike hypersurface. Moreover, since $H$ is completely determined by its orthogonal, we get the following duality
$$ H\cap \PAdS^{1,n} \to H^\perp \cap \PAdS^{1,n}$$
Hence, we have a correspondence between geodesic spacelike hypersurfaces of $\PAdS^{1,n}$ and points of $\PAdS^{1,n}$. Moreover, intersecting $H$ with the isotropic cone of $\R^{2,n}$ is the isotropic cone of $H$. Projectivising, it gives a sphere $\partial_\infty \H^{n}\cong \S^{n-1}$ in $\Ein^n$, boundary of the hypersurface $H\cap \PAdS^{1,n}\cong\H^n$.

We can lift the correspondence to the universal cover. If $p\in \widetilde{\AdS}^{1,n}$ and $\pi: \widetilde{\AdS}^{1,n}\to \PAdS^{1,n}$ the usual covering, consider $\widetilde{H}_p$ the unique lift of $\pi(p)^\perp$ that lies between $p$ and $\tau(p)$. Once can easily see that complete connected totally geodesic spacelike hypersurface of $\widetilde{\AdS}^{1,n}$ arises in this way from a
unique point $p$. This correspondence is equivariant under time-orientation-preserving isometries.

\begin{remark}\label{Slices_remark}
    Recall that $\widetilde{\AdS}^{1,n}$ is isometric to the warped product $D_n\times \R$ where $D_n$ is the open upper hemisphere of $\S^{n}$ with the metric $g_{hyp}-cosh(r)dt^2$ ($r$ is the distance from the north pole $N$). Now consider a horizontal slice $D_n\times\{t\}$, it is a totally geodesic spacelike hypersurface since it is invariant under time reflection at $t$. Moreover, since it is invariant under the stabilizer $\O(n)$ of $N$, its dual point is also invariant under $\O(n)$. Therefore, $D_n\times\{t\}=\TH_p$ where $p=(N,t-\frac{\pi}{2})$.
\end{remark}
\begin{remark}\label{symmetry_remark}
    Notice that if $z\in\TH_p$, then $\pi(z)\perp \pi(p)$, and by definition, if $p=(x,t)$ and $z=(w,r)$, then $z$ lies in the region $D_n\times]t,t+\pi[$ . By duality $p\in \TH_{\tau^{-1}(z)}$.
\end{remark}

\subsubsection{Intersection}

To study laminations, We will need  the following intersection lemma.
\begin{lemma}\label{intersection_hyperplane}
    Let $H_p$ and $H_q$ be two distinct Lorentzian hyperplanes in $\R^{2,n}$. Then $H_p\cap H_q \cap \AdS^{1,n} \neq \emptyset $ if and only if $span(p,q)$ is a Lorentzian plane. 
\end{lemma}

\begin{proof}
  First, notice that $H_p\cap H_q = span(p,q)^\perp $. Let us now consider all the case: 

\begin{itemize}
    \item If $span(p,q)$ is negative definite, then $span(p,q)^\perp$ is positive definite and therefore it does not intersects $\AdS^{1,n}$.
    \item If $span(p,q)$ is degenerate, then $span(p,q)^\perp$ is positive degenerate and thus, $H_p\cap H_q \cap \AdS^{1,n}=\emptyset$.
    \item  If $span(p,q)$ is Lorentzian, then $span(p,q)^\perp$ is a codimension-two Lorentzian space, and therefore $H_p\cap H_q \cap \AdS^{1,n} \neq \emptyset $. 
\end{itemize}
\end{proof}

We can now reformulate this intersection in the universal cover
\begin{lemma}\label{intersection_lemma_spacelike}
    In $\widetilde{\AdS}^{1,n}$, $\TH_p \cap \TH_q= \emptyset$ if and only if $p$ and $q$ are causally related.
\end{lemma}

\begin{proof}
    In the conformal model $D_n \times \R$ of $\widetilde{\AdS}^{1,n}$ where $D_n$ is the open upper hemisphere of $\S^n$. The points $p=(x,t)$ and $q=(y,s)$ are causally related if and only if $|s-t|\geq d_{\S^n}(x,y)$.
    If $|s-t|\geq d(x,y)$, then $p$ and $q$ are causally related, if $z\in\TH_p \cap \TH_q$, then $\pi(p),\pi(q)\in \pi(z)^\perp$ and, moreover, by remark \ref{symmetry_remark}, $p,q\in\TH_{\tau^{-1}(z)}$, which contradicts causality.
    
    Now, suppose $|s-t|<d(x,y)$, we have $\TH_p \cap \TH_q= \emptyset$ if and only if $\pi(\TH_p) \cap \pi(\TH_q)= \emptyset$. and we conclude by Lemma \ref{intersection_hyperplane}.
\end{proof}
\subsubsection{Laminations and foliations}

Using Lemma \ref{intersection_lemma_spacelike}, we get the following characterization: 
\begin{proposition}
    There is a one to one correspondence between codimension-one spacelike geodesic laminations of $\widetilde{AdS}^{1,n}$ and closed totally ordered subsets of $\widetilde{AdS}^{1,n}$. In particular, codimension-one spacelike geodesic foliations of $\widetilde{AdS}^{1,n}$ correspond to inextendible causal curves in $\widetilde{AdS}^{1,n}$.
\end{proposition}

\begin{proof}
    Let $\L$ be a lamination and $X$ its dual set. Consider its projection $T\subset\R$ on the time factor in $D_n \times \R$. By Lemma \ref{intersection_lemma_spacelike}, $T$ is an ordered set and $X$ is the graph of a $1$-Lipschitz map $f:T\to D_n$. Consider now the intersection $\L\cap \{N\} \times \R$, any leaf of $\L$ intersects $\{N\} \times \R$ in a unique point. Let $z=(N,s)$ be such an intersection point, it lies in a leaf $\TH_p$ with $p=((f(t),t))\in X$, now by remark \ref{symmetry_remark}, $p\in \TH_{\tau^{-1}(z)}$, which by remark \ref{Slices_remark} is the slice $D_n \times \{s-\frac{\pi}{2}\} $ and hence $s=t+\frac{\pi}{2}$. Thus we have 
    $\L\cap \{N\} \times \R=\{N\}\times \{T+\frac{\pi}{2}\}$
  Since $\L$ is closed, we see that $T$ is closed and therefore $X$ is closed. The inverse implication is trivial.
\end{proof}

\begin{example}
    Consider a negative definite plane $P\subset\R^{2,n}$, taking the orthogonal of each point in $P\cap \PAdS^{1,n}$ gives a codimension-one spacelike geodesic foliation. In the universal cover, it corresponds to the curve ${p}\times\R$. 
    
    \end{example}

We are now ready to prove Theorem \ref{Codim_spacelike_lamin}. Recall that $M=\widetilde{\Gamma}\backslash\widetilde{\AdS}^{1,n}$ is a closed Lorentz manifold of curvature $-1$ and suppose that it admits a codimension-one spacelike geodesic foliation $\L$. 
\begin{proof}[Proof of Theorem \ref{Codim_spacelike_lamin}]
Using the correspondence, $\L$ is determined by a $\widetilde{\Gamma}$-invariant closed totally ordered subset $X$ of $\widetilde{\AdS}^{1,n}$
    If $X$ is not a curve, then there is $p\leq q\in X$ for which the open region $\Omega$ delimited by $\TH_p$ and $\TH_q$ (i.e., intersection of the future of $\TH_p$ and past of $\TH_q$) does not contain any leaf of $\L$.
    In particular, for any $\gamma\in \widetilde{\Gamma}$, either $\gamma \Omega \cap \Omega =\emptyset$ or $\gamma \Omega= \Omega$. Consider now the subgroup 
    $$\widetilde{\Gamma}_\Omega=\{\gamma\in \widetilde{\Gamma}, \gamma \Omega= \Omega\} $$

The group $\widetilde{\Gamma}_\Omega$ acts freely, and properly discontinuously on $\Omega$. Moreover, since $\widetilde{\Gamma}_\Omega\backslash \Omega$ injects in $M$. It has finite volume. Now, any element of $\widetilde{\Gamma}_\Omega$ fixes the two hypersurfaces $\TH_p$ and $\TH_q$. Recall now that the stabilizer of a point $x\in \AdS$ is a conjugate of of $\O(1,n)$, with the duality, the stabilizer of spacelike geodesic hypersurface is also conjugated to $\O(1,n)$. In particular, the stabilizer of spacelike geodesic hypersurface does not act freely on $\widetilde{\AdS}^{1,n}$. Hence, $\widetilde{\Gamma}_\Omega$ is trivial and this implies that $\Omega$ has finite volume, which gives a contradiction. 

Thus, $X$ is a maximal causal curve in $\widetilde{\AdS}^{1,n}$ and $\L$ is in fact a foliation. In particular, $X\cong \R$ and since it is $\widetilde{\Gamma}$-invariant and the action of $\widetilde{\Gamma}$ on it is free (since the action on all $\widetilde{\AdS}^{1,n}$ is free). We get that $\widetilde{\Gamma}$ is abelian, which is never the case by \cite{zeghibAdS}.
    
\end{proof}

\section{Quotients of geodesic lightlike hypersurfaces}\label{Sec_quoti_light_hypsurf}

Let $S\subset \PAdS^{1,n}$ be a connected totally geodesic lightlike hypersurface. The hypersurface $S$ is determined by an isotropic line $\ell$ in $\R^{2+n}$. The subgroup in $\operatorname{PO}(2,n)$ that leaves invariant $S$ is the parabolic subgroup $\P_1\subset\operatorname{PO}(2,n)$ that stabilizes $\ell$. We have that the (index-two) identity component of $\P_1$ is given by  $$\left(\SO^{\operatorname{o}}(1,n-1)\times \R\right)\ltimes \R^n=\Sim^{\operatorname{o}}(\R^{1,n-1}).$$

We have the following geometric description. The induced metric on $S$ is degenerate. Its kernel is one-dimensional and tangent to the canonical foliation $\mathcal{L}$ of $S$ by null geodesics. The foliation $\mathcal{L}$ is transversally hyperbolic. More precisely, the degenerate metric on $S$ descends to a Riemannian metric on the reduction $S/\mathcal{L}$ which is globally isometric to the hyperbolic space $\H^{n-1}$.

The group $\Sim^{\operatorname{o}}(\R^{1,n-1})$ acts on the hypersurface $S$ preserving the foliation $\mathcal{L}$ and acts isometrically on $\H^{n-1}=S/\mathcal{L}$. The homothetic subgroup $H=\R\ltimes\R^{1,n-1}$ acts trivially on $\H^{n-1}$, i.e., it preserves individuall each lightlike geodesic $\mathcal{L}_x$ on which $H$ acts by affine transformations. The stabilizer $H_x\subset H$ of a point $x\in \mathcal{L}_x$ has the form $H_x=\R\ltimes V$ where $V\subset\R^{1,n-1}$ is a spacelike hyperplane that depends only on $\mathcal{L}_x$. The $V$-action on $\mathcal{L}_x$ is trivial. 

The projection of $S$ onto $\H^{n-1}$ is equivariant with respect to the projection of $\Sim^{\operatorname{o}}(\R^{1,n-1})$ onto $\SO^{\operatorname{o}}(1,n-1)$. Our aim is to prove the following.

\begin{theorem}\label{no compact quotient}
    There is no discrete subgroup $\Gamma\subset\Sim^{\operatorname{o}}(\R^{1,n-1})$ acting properly and cocompactly on $S$ except for $n\leq 4$. For $n=4$, compact quotients of $S$ are in one-to-one correspondence with Inoue surfaces of type $S^0$.
\end{theorem}


Suppose that such a $\Gamma\subset\Sim^{\operatorname{o}}(\R^{1,n-1})$ exists. Let $\pi:\Sim^{\operatorname{o}}(\R^{1,n-1})\longrightarrow\SO^{\operatorname{o}}(1,n-1)$ denote the quotient projection, $H=\ker(\pi)$, and $\Gamma_0=\Gamma\cap H$. 
\begin{proposition}\label{non-discrete}
        If $n\geq 3$ then $\pi(\Gamma)$ is not discrete.
\end{proposition}

\begin{proof}
    It is clear that $\pi(\Gamma)\subset\SO^{\operatorname{o}}(1,n-1)$ is cocompact. If $\pi(\Gamma)$ is discrete then it is a cocompact lattice and $\Gamma_0\simeq\Z\subset\R^{1,n-1}$. Indeed, the projection $\Gamma\backslash S\to\pi(\Gamma)\backslash\H^{n-1}$ onto the closed hyperbolic manifold $\pi(\Gamma)\backslash\H^{n-1}$ is a fibration by circles. That is, $\Gamma_0$ acts properly cocompactly on each lightlike geodesic in $S$. It follows that $\Gamma_0$ is isomorphic to $\Z$ and contained in $\R^{1,n-1}$ since it acts freely. In other words, $\Gamma_0$ is a lattice in a non-spacelike line $L\subset\R^{1,n-1}$. The line $L$ is normalized by the lattice $\pi(\Gamma)$. This cannot happen if $n\geq 3$.
\end{proof}

\begin{remark}
    The case where $n=1$ is trivial, i.e., $S$ is a lightlike geodesics in $\AdS^{1,1}$ invariant under the group $\Aff^+(\R)$ and it admits a compact quotient. If $n=2$ then $S\simeq AN\subset \PSL(2,\R)$ is invariant under the group $AN\times AN$. The abelian subgroup $\R^2=A\times N$ acts freely transitively on $S$ ($A$ acts on the left and $N$ on the right). It follows that $S$ admits compact quotients.
\end{remark}

So in what follows $n\geq 3$ and, by Proposition \ref{non-discrete}, $\pi(\Gamma)$ is non-discrete. Let $I=\overline{\pi(\Gamma)}\subset\SO^{\operatorname{o}}(1,n-1) $ denote the topological closure of $\pi(\Gamma)$ and $I^{\operatorname{o}}$ be its identity component.

Let $P=\left(\SO(n-2)\times\R\right)\ltimes \R^{n-2}\subset \SO^{\operatorname{o}}(1,n-1)$ be the (identity component of) the parabolic subgroup defined as the stabilizer of an isotropic line in $\R^{1,n-1}$. We write $P=MAN$ where $M=\SO(n-2)$, $A=\R$, and $N=\R^{n-2}$. Note that $P$ is isomorphic to the similarity group of the Euclid space $\R^{n-2}$.

\begin{lemma}\label{Nil}
    Up to conjugacy, $I\subset P$ and $N\subset I^{\operatorname{o}}$. Moreover, $I/I^{\operatorname{o}}\subset MA$ is a closed cocompact subgroup.
\end{lemma}

\begin{proof}
    This follows from \cite[Thm. 1.2]{Witte1990} since $P$ is, up to conjugacy, is the unique proper parabolic subgroup of $\SO(1,n-1)$.
\end{proof}

We obtain that $\Gamma\subset (P\times \R)\ltimes\R^{1,n-1}$

\begin{lemma}
   Up to finite index, $\Gamma$ is a cocompact lattice in a closed connected Lie subgroup $W\subset(P\times \R)\ltimes\R^{1,n-1}$ which acts properly transitively on $S$.

\end{lemma}

\begin{proof}
    A discrete subgroup of an amenable Lie group is virtually solvable (see \cite[Lemma 2.2]{Milnor1977}). The existence of $W$ follows then from \cite[Sect. 1.6]{fried1983three}.
\end{proof}

\begin{lemma}\label{lightlike line}
    We have $W\cap \R^{1,n-1}=L$, where $L$ is the lightlike line which is normalized by $P$ 
\end{lemma}

\begin{proof}
    First, the intersection is non-trivial. Indeed, let $W^\prime$ denote the projection of $W$ to $MAN$. We have that $W^\prime$ is a connected cocompact subgroup of $MAN$. It follows that $W^\prime$ contains $N$ and its projection to $A$ is surjective. In particular $W^\prime$ is non-unimodular. Since $W$ is unimodular (it contains a lattice), we obtain that the intersection $W\cap H=L$ is non-trivial where $H$ is the homothetic group $\R\ltimes \R^{1,n-1}$ (otherwise $W$ is isomorphic to $W^\prime$ which is impossible). 
    
    Moreover, $L$ acts properly on $S$. Thus $L$ must be a non-spacelike line in $\R^{1,n-1}$. On the other hand, $W^{\prime}$ normalizes $L$. Since $W^\prime \subset MAN$ is cocompact, we deduce that $L$ is exactly the lightlike line normalized by $P=MAN$.
\end{proof}

\begin{lemma}
    We have, up to conjugacy, that $N\subset W$ where $N$ is the nilradical of $P=MAN$.
\end{lemma}

\begin{proof}

Let $W_0=W\cap \left((N\times \R)\ltimes \R^{1,n-1}\right)$. We have by Lemma \ref{lightlike line} that $L\subset W_0$ and Lemma \ref{Nil} that $p(W_0)=N$ where $p:(N\times \R)\ltimes \R^{1,n-1}\to N$ is the quotient projection. We argue that $W_0$ is contained in the nilradical $N\ltimes\R^{1,n-1}$. Indeed, if $a\in W_0$ has non-trivial projection on $\R$, then $$\det(\operatorname{Ad}(a)\mid_W)=\det(\operatorname{Ad}(a)\mid_{W_0})=\det(\operatorname{Ad}(a)\mid_L)\neq 1$$ which contradicts the unimodularity of $W$. So $W_0\subset N\ltimes\R^{1,n-1}$.

Now, Let $G$ denote the ``special'' normalizer of $W_0$, i.e. the subgroup of elements of $(P\times \R)\ltimes\R^{1,n-1}$ which normalize $W_0$ and has determinant $1$ when acting on it. Then $G$ is a Zariski closed subgroup of $(P\times \R)\ltimes\R^{1,n-1}$.

We have that $W\subset G$. It follows that $G$ contains an element $g$ whose projection to $A$, denoted $g_1$, is non-trivial (because $\pi(\Gamma)$ is cocompact in $P$). Moreover, the projection of $g$ to $\R$, denoted $g_2$, is also non-trivial. Indeed, we have $$\det(\operatorname{Ad}(g)\mid_W)=\det(\operatorname{Ad}(g)\mid_{W_0})=\det(\operatorname{Ad}(g_2)\mid_L).\det(\operatorname{Ad}(g_1)\mid_{W_0/L=N})$$

which implies that $\det(\operatorname{Ad}(g_2)\mid_L)\neq 1$ and, thus, $g_2$ is non-trivial.

Let $g=g_sg_u$ be the Jordan decomposition of $g$ where $g_s$ denotes the semisimple part and $g_u$ denotes the unipotent part. Since $G$ is algebraic, we have that both $g_s$ and $g_u$ are contained in $G$. Moreover, we may assume, up to conjugating $G$, that $g_s\in (\SO(n-2)\times A\times \R)$ whose projections $g_1$ and $g_2$ to $A$ and $\R$ are non-trivial. The $\operatorname{Ad}(g_s)$-action on $N\ltimes \R^{1,n-1}$ is as follows
\begin{itemize}
    \item Modulo a rotation in $\SO(n-2)$, we have $$\operatorname{Ad}(g_s)\mid_N=\operatorname{Ad}(g_1)\mid_N=\operatorname{diag}(\underbrace{e^t, e^t, \dots, e^t}_{n-2})$$ for some $t\neq 0.$
    \item The $\operatorname{Ad}(g_1)$-action on $\R^{1,n-1}$ is given by $\operatorname{diag}(e^t,e^{-t}, \Id_{n-2})$ where the first coordinate correspond to the lightlike line $L$.
    \item The $\operatorname{Ad}(g_2)$-action on $\R^{1,n-1}$ is given by a homothety $\operatorname{diag}(e^u,e^u, \ldots ,e^u)$ for some $s\neq 0$
    \item The $\operatorname{Ad}(g_1g_2)$-action on $\R^{1,n-1}$ is given by  $\operatorname{diag}(e^{u+t},e^{u-t},e^u, \ldots ,e^u)$.
    
\end{itemize}

Since $g_s$ acts unimodularly on $W_0$ and $W_0$ projects equivariantly on $N$, we deduce that $(n-2)t+u+t=0$. Hence $u=-(n-1)t$. In particular, $t$, $u$, $u+t$, and $u-1$ are pairwise different. It follows that the eigen-space for $\operatorname{Ad}(g_s)$ in $N\ltimes \R^{1,n-1}$ corresponding the the eigenvalue of modulus $e^t$   is exactly $N$. Since the projection of $W_0$ onto $N$ is surjective and equivariant, we deduce that $N\subset W_0$.


\end{proof}

We obtain, up to a conjugacy, that $N\oplus L= W\cap \left( (N\times \R)\ltimes \R^{1,n-1}\right)$. The projection of $W$ on $A\times \R$, denoted $D$, acts unimodularly on $N\oplus L$. Since both $A$ and $\R$ acts by homotheties on $N$ and $L$, we deduce that $D$ has the form $\operatorname{diag} \left((e^t, \ldots, e^t), e^{-(n-2)t}\right)$ when acting diagonally on $N\oplus L=\R^{n-2}\oplus \R$.

We have shown that $W\subset(\SO(n-2)\times D)\ltimes (N\oplus L)$. In other words,

\begin{corollary}\label{Lattice}
    Compact quotients of $S$ are in one-to-one correspondence with (torsion-free) cocompact lattices of $(\SO(n-2)\times D)\ltimes (N\oplus L)$.
\end{corollary}

\subsection{Case n>4.} Assume that $\dim(S)=n>4$. It follows from the work of Epstein \cite{epstein1984transversely} that a compact quotient $\Gamma\backslash S$ is, up to finite cover, a circle bundle over the hyperbolic manifold $\pi(\Gamma)\backslash \H^{n-1}$. In particular, $\pi(\Gamma)$ is discrete. This contradicts Proposition \ref{non-discrete}. Hence $S$ does not admit compact quotients.

\subsection{Case n=4} If $\dim(S)=4$ then by Corollary \ref{Lattice}, compact quotients $\Gamma\backslash S$ are given by cocompact lattices $\Gamma\subset (\SO(2)\times D)\ltimes (\R^2\oplus \R)$ where $D=\operatorname{diag}(e^t,e^t,e^{-2t})$. Such lattices exists. These are exactly Inoue surfaces of type $S^0$, (see \cite{Inoue74} or \cite{FZ25} and the references therin for more details).

\subsection{Case n=3} Compact quotients of $S$, when $\dim(S)=3$, are in correspondence with quotients $\Gamma\backslash \operatorname{Sol}$ where $\operatorname{Sol}= D\ltimes (\R\oplus \R)$, with $D=\operatorname{diag}(e^t, e^{-t})$, and $\Gamma\subset \operatorname{Sol}$ is a cocompact lattice.








\bibliographystyle{plain}
\bibliography{Bib.bib}

\end{document}